\documentclass[12pt]{amsart}
\usepackage{amssymb,latexsym,amsmath,amsthm,enumitem,mathrsfs}

\let\AMScurvearrowright\curvearrowright

\usepackage[margin=1in]{geometry}
\usepackage{amsrefs, amssymb, amsfonts, epsfig, mathtools, fdsymbol, float, graphicx, comment, xcolor, tikz-cd}
\usepackage[all]{xy}

\usepackage{fancyhdr}
\usepackage{xcolor}
\usepackage{bbm}
\usepackage{stmaryrd}
\usepackage{mathrsfs}
\usepackage[hypertexnames=false]{hyperref}

\usepackage{diagbox}
\usepackage{array}

\usetikzlibrary{arrows}
\usetikzlibrary{positioning}

\let\curvearrowright\AMScurvearrowright

\usepackage{cleveref}

\usepackage{needspace}

\title{very flexible stability and invariant random subgroups}
\author{Jacob Willis}
\date{}

\theoremstyle{plain}
\newtheorem{thm}{Theorem}[section]
\newtheorem{lem}[thm]{Lemma}
\newtheorem{propn}[thm]{Proposition}
\newtheorem{coroll}[thm]{Corollary}

\theoremstyle{definition}
\newtheorem{defn}[thm]{Definition}
\newtheorem{ex}[thm]{Example}

\newtheorem{rmrk}[thm]{Remark}

\DeclareMathOperator{\GL}{GL}

\DeclareMathOperator{\IRS}{IRS}

\DeclareMathOperator{\Stab}{Stab}
\DeclareMathOperator{\stat}{stat}
\DeclareMathOperator{\Sub}{Sub}
\DeclareMathOperator{\supp}{supp}
\DeclareMathOperator{\Sym}{Sym}
\DeclareMathOperator{\flex}{flex}

\DeclareMathOperator{\findex}{f.i.}
\DeclareMathOperator{\stab}{Stab}

\DeclareMathOperator{\sch}{Sch}

\DeclareMathOperator{\inj}{Inj}
\DeclareMathOperator{\Perm}{P}
\DeclareMathOperator{\coso}{C}
\DeclareMathOperator{\local}{l}
\DeclareMathOperator{\vf}{vf}
\DeclareMathOperator{\pvf}{\mkern-5mu vf}

\DeclareMathOperator{\pflexible}{\mkern-3mu f}
\DeclareMathOperator{\lin}{lin}
\DeclareMathOperator{\plin}{\mkern-3mu lin}

\DeclareMathOperator{\prme}{\mathbb{P}}
\DeclareMathOperator{\coF}{Co(\mathbb{F})}
\DeclareMathOperator{\cogen}{Co}
\DeclareMathOperator{\constc}{\alpha}
\DeclareMathOperator{\pconstc}{\mkern-5mu \alpha}
\DeclareMathOperator{\SL}{SL}
\DeclareMathOperator{\BS}{BS}

\DeclareMathOperator{\intervalset}{\mathbb{I}} 
\DeclareMathOperator{\pintervalset}{\mkern-3mu \mathbb{I}}
\DeclareMathOperator{\gen}{gen}
\DeclareMathOperator{\pow}{\mathcal{P}}
\DeclareMathOperator{\partially}{p}
\DeclareMathOperator{\AFI}{AFI}

\begin{document}

\begin{abstract}
We characterise very-flexible-permutation-stability in terms of invariant random subgroups for finitely generated amenable groups. This allows us to show that every finitely generated amenable LERF group is very-flexibly-permutation-stable, and that there exist finitely presented amenable residually finite groups that are not very-flexibly-permutation-stable. We also introduce a spectrum of stability and show how it is characterised in terms of invariant random subgroups. Our results have analogues for local-permutation-stability.
\end{abstract}

\maketitle

\tableofcontents
\newpage

\section{Introduction} 
Let $\Gamma$ be a finitely generated discrete group. Present $\Gamma$ as a quotient of a finitely generated free group $\mathbb{F}$ with quotient map $\pi \colon \mathbb{F} \twoheadrightarrow \Gamma$. Let $X \subseteq Y$ be nonempty finite sets, and let $\Sym(X)$ and $\Sym(Y)$ denote the corresponding symmetric groups. For $\sigma \in \Sym(X)$ and $\tau \in \Sym(Y)$, we define the \emph{restricted Hamming distance} between $\sigma$ and $\tau$ by  
\begin{equation*}
d_{X}(\sigma, \tau|_{X}) = \frac{1}{\lvert X \rvert} \lvert \{ x \in X \mid \sigma(x) \neq \tau(x) \} \rvert \text{.}
\end{equation*}
When $X=Y$, this is the normalised Hamming metric $d_{X}(\sigma, \tau)$, which is bi-invariant. 

Let $(X_n)$ be a sequence of (nonempty) finite sets. A sequence of maps $(\phi_n \colon \Gamma \to \Sym(X_n))$ is called an \emph{almost-homomorphism} of $\Gamma$ if, for all $g, h \in \Gamma$,
\begin{equation*}
d_{X_n}(\phi_n(gh), \phi_n(g)\phi_n(h)) \to 0 \quad \text{as } n \to \infty\text{.}
\end{equation*}
Given finite sets $Y_n \supseteq X_n$ and maps $\psi_n \colon \Gamma \to \Sym(Y_n)$, we say that   
$(\phi_n)$ is \emph{very-flexibly-close} to $(\psi_n)$ if, for all $g \in \Gamma$,
\begin{equation*}
d_{X_n}(\phi_n(g), \psi_n(g)|_{X_n}) \to 0 \quad \text{as } n \to \infty\text{.}
\end{equation*}
In this case we say that $(\phi_n)$ is \emph{flexibly-close} to $(\psi_n)$ if $\lvert X_n \rvert / \lvert Y_n \rvert \to 1$, and $(\phi_n)$ is \emph{close} to $(\psi_n)$ if $ X_n  =  Y_n $ for every $n$.  

The group $\Gamma$ is \emph{very-flexibly-permutation-stable} ($\Perm_{\pvf}$-stable) if, for every almost-homomor\-phism $(\phi_n)$ of $\Gamma$, there exists a sequence of homomorphisms $(\psi_n)$ of $\Gamma$ such that $(\phi_n)$ is very-flexibly-close to $(\psi_n)$. If in addition we can replace ``very-flexibly-close'' with ``flexibly-close'' or ``close'', then $\Gamma$ is, respectively, \emph{flexibly-permutation-stable} ($\Perm_{\pflexible}$-stable) or \emph{permutation-stable} ($\Perm$-stable). Thus
\begin{equation} \label{implication_stab_3}
\Perm\text{-stable} \Longrightarrow \Perm_{\pflexible}\text{-stable} \Longrightarrow \Perm_{\pvf}\text{-stable}\text{.}
\end{equation}
Becker and Lubotzky introduced the two flexible notions in \cite[Section 4.4]{BECKER2020108298}. Recall that a subgroup $H \leq \Gamma$ is \emph{separable} in $\Gamma$ if it is equal to the intersection of all finite-index subgroups of $\Gamma$ containing $H$. The group $\Gamma$ is  \emph{locally extended residually finite} (LERF) if every finitely generated subgroup of $\Gamma$ is separable in $\Gamma$. At the end of \cite{BeckerLubotzkyThom:2019}, Becker, Lubotzky and Thom ask \cite[Question 8.6]{BeckerLubotzkyThom:2019} whether every finitely generated amenable LERF group is $\Perm$-stable. We will show the following (see Theorem \ref{LERF_UAFI}).

\begin{thm} \label{fg+am+lerf-vf}
Every finitely generated amenable LERF group is $\Perm_{\pvf}$-stable.
\end{thm} 

Abels groups (Definition \ref{abel_def_gp}) were the first examples of amenable groups that are finitely presented and residually finite but not $\Perm$-stable \cite[Corollary 8.7]{BeckerLubotzkyThom:2019}. We strengthen this result (see Theorem \ref{able}). 

\begin{thm} \label{abels-not-vf}
For any prime $p$, the Abels group $A_p$ is finitely presented, amenable and residu\-ally finite, but not $\Perm_{\pvf}$-stable. 
\end{thm}

This is in contrast to Hilbert--Schmidt-stability, as a finitely generated amenable group is very-flexibly-Hilbert--Schmidt-stable if and only if it is residually finite \cite[Corollary 6.6]{ECKHARDT2023109954}.

 To prove Theorems \ref{fg+am+lerf-vf} and \ref{abels-not-vf} we will give a criterion for $\Perm_{\pvf}$-stability in terms of invariant random subgroups, similar to the criterion for $\Perm$-stability given by Becker, Lubotzky and Thom in \cite{BeckerLubotzkyThom:2019}. Let $\Sub(\Gamma)$ be the space of subgroups of $\Gamma$ equipped with the Chabauty topology (see Section \ref{IRS_section}), and let $\Sub_{\findex}(\Gamma)$ be the subspace consisting of the finite-index subgroups of $\Gamma$. We denote by $\prme(\Gamma)$ the space of Borel probability measures on $\Sub(\Gamma)$ equipped with the weak-$*$ topology. We will call an element of $\prme(\Gamma)$ a \emph{probability measure of $\Gamma$}.  Let $\IRS(\Gamma)$ be the subspace of $\prme(\Gamma)$ consisting of all measures that are invariant with respect to the conjugation action of $\Gamma$ on $\Sub(\Gamma)$. An element of $\IRS(\Gamma)$ is an \emph{invariant random subgroup} (IRS) of $\Gamma$. Using the fixed epimorphism $\pi \colon \mathbb{F} \twoheadrightarrow \Gamma$, there is an embedding of $\Sub(\Gamma)$ into $\Sub(\mathbb{F})$ by the preimage under $\pi$. Consequently, we can think of $\prme(\Gamma)$ as a subspace of $\prme(\mathbb{F})$, and $\IRS(\Gamma)$ as a subspace of $\IRS(\mathbb{F})$. Let $\prme_{\findex}(\Gamma)$ be the subspace of $\prme(\Gamma)$ consisting of all the measures that are atomic and whose atoms are finite-index subgroups. We will call the elements of $\prme_{\findex}(\Gamma)$ the \emph{finite-index} elements of $\prme(\Gamma)$. We define $\IRS_{\findex}(\Gamma)=\prme_{\findex}(\Gamma) \cap \IRS(\Gamma)$ to be the space of finite-index IRSs of $\Gamma$. Define the closures $\prme_{\cogen}(\Gamma)= \overline{\prme_{\findex}(\Gamma)}$ and $\IRS_{\cogen}(\Gamma)= \overline{\IRS_{\findex}(\Gamma)}$. An IRS in $\IRS_{\cogen}(\Gamma)$ is called \emph{cosofic} in $\Gamma$. Define $\IRS_{\coF}(\Gamma)= \IRS(\Gamma) \cap \IRS_{\cogen}(\mathbb{F})$ to be the space of IRSs of $\Gamma$ that are cosofic in $\mathbb{F}$. The following Theorem is the main tool in \cite{BeckerLubotzkyThom:2019} that was used to produce many examples of $\Perm$-stable groups (see \cite[Theorem 1.2]{BeckerLubotzkyThom:2019} for such examples).

\begin{thm}[{\cite[Theorem 1.3]{BeckerLubotzkyThom:2019}}] \label{BLT_main}
Let $\Gamma$ be a finitely generated group.
\begin{itemize}
\item[\textup{(i)}] If $\Gamma$ is $\Perm$-stable, then $\IRS_{\coF}(\Gamma) = \IRS_{\cogen}(\Gamma)$.
\item[\textup{(ii)}] Suppose $\Gamma$ is amenable. Then $\Gamma$ is $\Perm$-stable if and only if
$\IRS(\Gamma) = \IRS_{\cogen}(\Gamma)$.   
\end{itemize}
\end{thm}
The inclusions $\IRS_{\cogen}(\Gamma) \subseteq \IRS_{\coF}(\Gamma) \subseteq \IRS(\Gamma)$ are immediate. We will prove the following similar result for $\Perm_{\pvf}$-stability (see Section \ref{vfs_section}).

\begin{thm} \label{main}
Let $\Gamma$ be a finitely generated group.
\begin{itemize}
\item[\textup{(i)}] If $\Gamma$ is $\Perm_{\pvf}$-stable, then $\IRS_{\coF}(\Gamma) \subseteq \prme_{\cogen}(\Gamma)$.  
\item[\textup{(ii)}] Suppose $\Gamma$ is amenable. Then $\Gamma$ is $\Perm_{\pvf}$-stable if and only if $\IRS(\Gamma) \subseteq \prme_{\cogen}(\Gamma)$.
\end{itemize}
\end{thm}

In particular, for amenable $\Gamma$, Lemma \ref{supp_to_sub}(iii) gives
\begin{equation*}
 \Gamma\text{ is }\Perm_{\pvf}\text{-stable}
 \ \Longleftrightarrow\
 \supp ( \mu) \subseteq \overline{\Sub_{\findex}(\Gamma)}
 \quad\text{for every }\mu\in\IRS(\Gamma)\text{.}
\end{equation*}
where $\supp ( \mu)$ denotes the support of $\mu$ (Definition \ref{supp_def_mu}). If $\Gamma$ is LERF then $\overline{\Sub_{\findex}(\Gamma)}=\Sub(\Gamma)$ (by Proposition \ref{LERF_cl}), giving Theorem \ref{fg+am+lerf-vf}. Abels groups fail this criterion (see Theorem \ref{able}), giving Theorem \ref{abels-not-vf}. It follows from Theorems \ref{BLT_main}(ii) and \ref{main}(ii) that an amenable group $\Gamma$ is $\Perm_{\pvf}$-stable but not $\Perm$-stable if and only if every IRS of $\Gamma$ is a limit of finite-index probability measures of $\Gamma$, but not every IRS of $\Gamma$ is a limit of finite-index IRSs of $\Gamma$. 

\begin{ex} \label{free_ex}
Every IRS of a nonabelian free group $\mathbb{F}$ (which is non-amenable and trivially $\Perm$-stable) is a limit of finite-index probability measures of $\mathbb{F}$, but not every IRS of $\mathbb{F}$ is a limit of finite-index IRSs of $\mathbb{F}$. Indeed, non-sofic groups were constructed in \cite{OpenAI26}; see also \cite{FFF26}. Therefore $\IRS(\mathbb{F}) \neq \IRS_{\cogen}(\mathbb{F})$ (by Proposition \ref{r-l-c}\textup{(iii)}). Since $\mathbb{F}$ is LERF \cite{hall1949coset}, every subgroup of $\mathbb{F}$ is a limit of finite-index subgroups of $\mathbb{F}$ with respect to the Chabauty topology (by Proposition \ref{LERF_cl}) and so $\prme_{\cogen}(\mathbb{F}) = \prme(\mathbb{F})$ (by Lemma \ref{co_alt_set}). Hence $\IRS(\mathbb{F}) \subseteq \prme_{\cogen}(\mathbb{F})$.      
\end{ex}

\begin{ex}
It was shown in the Introduction of \cite{BeckerLubotzkyThom:2019} that there exist non-amenable groups $\Gamma$ such that $\IRS(\Gamma) = \IRS_{\cogen}(\Gamma)$ but $\Gamma$ is not $\Perm$-stable. They explain that, for example, $\SL_d(\mathbb{Z})$ is not $\Perm$-stable for $d \ge 3$ \cite{BECKER2020108298} but all of its IRSs are cosofic in itself (by a corollary of the Stuck--Zimmer Theorem \cite{stuck-zimmer}). It is also true that there exist non-amenable groups $\Gamma$ such that $\IRS(\Gamma) \subseteq \prme_{\cogen}(\Gamma)$ but $\Gamma$ is not $\Perm_{\pvf}$-stable. For example, for all $n,m \in \mathbb{Z}$ such that $\lvert n \rvert = \lvert m \rvert \ge 2$, the Baumslag--Solitar group $\BS(m,n)$ is LERF \cite[Theorem 2]{wong1993subgroup}, and so satisfies the IRS condition by the same argument as Example \ref{free_ex}, but it is not $\Perm_{\pvf}$-stable by \cite[Corollary B]{IOANA2020108729}. 
\end{ex}

Thom \cite[Theorem A]{Thom2026} proved $\Perm_{\pflexible}$-stability for $\SL_d(\mathbb{Z})$ with $d\geq6$ and $\mathrm{Sp}_{2g}(\mathbb{Z})$ with $g\geq5$. These groups are infinite sofic groups with property $(T)$, and therefore not $\Perm$-stable \cite[Theorem 1.3(i)]{BECKER2020108298}. Hence the first implication in (\ref{implication_stab_3}) is strict. Ioana \cite[Lemma 3.2]{IOANA2020108729} proved that the first implication in (\ref{implication_stab_3}) is reversible for amenable groups and the second is reversible for groups with property $(\tau)$. Therefore property $(T)$ groups cannot distinguish the two flexible notions of $\Perm$-stability. In \cite{BeLuMo}, Becker, Lubotzky and Mosheiff introduced a more refined range of stability properties between $\Perm_{\pflexible}$-stability and $\Perm_{\pvf}$-stability. In \cite[Section 3]{BeLuMo} they explore what these different stability properties mean for the IRSs of the group. We will define our own spectrum of stability, capturing the linear growth of these stability properties, and show they translate into the language of IRSs more directly, relying only on the IRSs that appear in convex decompositions of cosofic IRSs (see Theorem \ref{alpha-stab}). We define this spectrum as follows.    

Let $ \constc \in [0,1]$. We say $(\phi_n)$ is \emph{$\constc$-flexibly-close} to $(\psi_n)$ if $(\phi_n)$ is very-flexibly-close to $(\psi_n)$ and
\begin{equation*}
\limsup_{n \rightarrow \infty}\frac{\lvert X_n \rvert}{\lvert Y_n \rvert}\in [\constc , 1]\text{.}
\end{equation*}
The group $\Gamma$ is \emph{$\constc$-flexibly-permutation-stable} ($\Perm_{\pconstc}$-stable) if, for every almost-homomorphism $(\phi_n)$ of $\Gamma$, there exists a sequence of homomorphisms $(\psi_n)$ of $\Gamma$ such that $(\phi_n)$ is $\constc$-flexibly-close to $(\psi_n)$. It is clear that $\Perm_{\mkern-4mu 0}$-stability is equivalent to $\Perm_{\pvf}$-stability, and it is also the case that $\Perm_{\mkern-4mu 1}$-stability is equivalent to $\Perm_{\pflexible}$-stability (Lemma \ref{usual-flex-def}). Every finite-index subgroup of a $\Perm_{\pvf}$-stable group is $\Perm_{\pvf}$-stable \cite[Lemma 3.3]{IOANA2020108729}. More generally, a finite-index subgroup of a $\Perm_{\pconstc}$-stable group with index $k$ is $\Perm_{\mkern-4mu \alpha /k}$-stable (by Lemma \ref{findex-k}).       

Define $\IRS_{0}(\Gamma)= \IRS_{\coF}(\Gamma) \cap \prme_{\cogen}(\Gamma)$ and for $ \constc \in (0,1]$ define $\IRS_{\constc}(\Gamma)$ as the set of all $\mu \in \IRS_{\coF}(\Gamma)$ such that there exist $\lambda \in \IRS_{\coF}(\Gamma)$ and $t \in [ \constc , 1]$ such that $t\mu+(1-t)\lambda \in \IRS_{\cogen}(\Gamma)$. It is clear that $\IRS_{\constc}(\Gamma) \subseteq \IRS_{\coF}(\Gamma)$ for all $\constc \in [0,1]$. This perspective allows us to subsume Theorems \ref{BLT_main} and \ref{main} into the following more general Theorem (see Theorem \ref{all_ver_stab_main}).

\begin{thm} \label{alpha-stab}
Let $\Gamma$ be a finitely generated group.
\begin{itemize}
\item[\textup{(i)}] If $\Gamma$ is $\Perm_{\pconstc}$-stable, then $\IRS_{\coF}(\Gamma) = \IRS_{\constc}(\Gamma)$. 
\item[\textup{(ii)}] Suppose $\Gamma$ is amenable. Then $\Gamma$ is $\Perm_{\pconstc}$-stable if and only if $\IRS(\Gamma) = \IRS_{\constc}(\Gamma)$.
\end{itemize}
\end{thm}

We can define a finer spectrum of stability using the half-open intervals $(\constc,1]$  for $\constc \in [0,1)$ (see Section \ref{types_of_perm_section}). One such notion is defined as follows. We say $(\phi_n)$ is \emph{linearly-flexibly-close} to $(\psi_n)$ if $(\phi_n)$ is very-flexibly-close to $(\psi_n)$ and
\begin{equation*}
\limsup_{n \rightarrow \infty}\frac{\lvert X_n \rvert}{\lvert Y_n \rvert}\in (0 , 1]\text{.}
\end{equation*}
The group $\Gamma$ is \emph{linearly-flexibly-permutation-stable} ($\Perm_{\plin}$-stable) if, for every almost-homomor\-phism $(\phi_n)$ of $\Gamma$, there exists a sequence of homomorphisms $(\psi_n)$ of $\Gamma$ such that $(\phi_n)$ is linearly-flexibly-close to $(\psi_n)$. Every finite-index subgroup of a $\Perm$-stable group is $\Perm_{\plin}$-stable, as more generally every finite-index subgroup of a $\Perm_{\plin}$-stable group is $\Perm_{\plin}$-stable (by Corollary \ref{findex-lin}).

Let $K$ be a convex subset of $\prme(\mathbb{F})$. A \emph{face} $F$ of $K$ is a convex subset of $K$ such that, for all $p,q \in K$ and $t \in (0,1)$, if $tp+(1-t)q \in F$, then $p,q \in F$ (see Section \ref{faces_section}). Note that $\IRS(\Gamma)$, $\IRS_{\cogen}(\Gamma)$, and $\IRS_{\coF}(\Gamma)$ are convex subsets of $\prme(\mathbb{F})$ (see Section \ref{IRS_section}). We will prove the following (see Corollary \ref{all_face_ver}).

\begin{thm} \label{face-main}  
Let $\Gamma$ be a finitely generated group.
\begin{itemize}
\item[\textup{(i)}] If $\Gamma$ is $\Perm_{\plin}$-stable, then $\IRS_{\cogen}(\Gamma)$ is not contained in any proper face of $\IRS_{\coF}(\Gamma)$. 
\item[\textup{(ii)}] Suppose $\Gamma$ is amenable. Then $\Gamma$ is $\Perm_{\plin}$-stable if and only if $\IRS_{\cogen}(\Gamma)$ is not contained in any proper face of $\IRS(\Gamma)$. 
\end{itemize}
\end{thm}

This, for example, shows that the set of all IRSs of the Abels group $A_p$ which are cosofic in $A_p$ is contained in some proper face of $\IRS(A_p)$ (by Theorem \ref{abels-not-vf}). Note that $\IRS_{\findex}(\Gamma)$ is always a face of $\IRS(\Gamma)$ and $\IRS_{\coF}(\Gamma)$. More generally, in a Choquet simplex $K$ (such as $\IRS(\Gamma)$), the closure of a face $F$ is also a face if and only if the extreme points of $\overline{F}$ are extreme points of $K$ \cite[Proposition 4.4]{roy1975closures}. 

In \cite{bradford2024local}, Bradford introduced a local version of stability which is defined as follows. The sequence of maps $(\psi_n \colon \Gamma \to \Sym(Y_n))$ is a \emph{partial-homomorphism} if, for every $g, h \in \Gamma$, there exists an integer $N$ such that
\begin{equation*}
\psi_n(gh) = \psi_n(g)\psi_n(h) \quad \text{for all } n \ge N\text{.}
\end{equation*}
The group $\Gamma$ is \emph{very-flexibly-locally-permutation-stable} ($\Perm_{\pvf}^{\local}$-stable) if, for every almost-hom\-om\-orphism $(\phi_n)$ of $\Gamma$, there exists a partial-homomorphism $(\psi_n)$ of $\Gamma$ such that $(\phi_n)$ is very-flexibly-close to $(\psi_n)$. Similarly, we can define what it means for $\Gamma$ to be \emph{locally-permutation-stable} ($\Perm^{\local}$-stable), \emph{flexibly-locally-permutation-stable} ($\Perm_{\pflexible}^{\local}$-stable), \emph{$\constc$-flexibly-locally-permuta\-tion-stable} ($\Perm_{\pconstc}^{\local}$-stable) and \emph{linearly-flexibly-locally-permut\-ation-stable} ($\Perm_{\plin}^{\local}$-stable) by replacing the ``sequence of homomorphisms'' by a ``partial-homomor\-phism'' in the corresponding non-local definition of each notion.

A local version of Theorem \ref{BLT_main}(ii) was proved by Bradford in \cite{bradford2024local} (see Section \ref{partial_section}). We will show corresponding local versions of Theorems \ref{main}, \ref{alpha-stab}, and \ref{face-main} (see Theorems \ref{local_thm_1.4} and \ref{all_ver_stab_main} and Corollary \ref{all_face_ver}). This allows us to give a local version of Theorem \ref{fg+am+lerf-vf} in which LERF is replaced by a weaker property that we call UAFI (see Section \ref{UAFI_section} and Theorem \ref{LERF_UAFI}).

For finitely presented groups, each version of local stability is equivalent to its corresponding non-local version, as any partial-homomorphism would eventually define a close sequence of homomorphisms (for example, see \cite[Lemma 2.14]{bradford2024local}). This means that the preceding examples of finitely presented groups also apply in the local setting. Most notably, the Abels group $A_p$ is not $\Perm_{\pvf}^{\local}$-stable. Since $A_p$ is residually finite, it is trivially LEF (Definition \ref{rf,lef,sof}(ii)). This is again in contrast to Hilbert--Schmidt-stability, as a finitely generated amenable group is very-flexibly-locally-Hilbert--Schmidt-stable if and only if it is LEF \cite[Theorem D]{fournier2025local}.

Many definitions and proofs in this paper could be adapted to other types of stability. This is especially true for Hilbert--Schmidt-stability, as, for amenable groups, this property can be characterised in terms of the traces on $\Gamma$ \cite{hadwin2018stability} in a way that mirrors how $\Perm$-stability can be characterised in terms of the IRSs of $\Gamma$. This would allow a spectrum of Hilbert--Schmidt-stability to be characterised by properties of the group's space of traces.

\subsection{Acknowledgements}
I thank Francesco Fournier-Facio and Gareth Wilkes for comments on early drafts of parts of this paper, and Henry Bradford for valuable feedback throughout its preparation.

\section{Types of permutation-stability} \label{types_of_perm_section}

We will now define the spectrum of stability more generally. Let $\intervalset$ be an interval of the form 
\begin{equation} \label{intervalset_def}
( \constc ,1] \quad \text{for } \constc \in [0,1) \quad \text{or} \quad [ \constc ,1] \quad \text{for }  \constc \in [0,1] \text{.}
\end{equation}
An almost-homomorphism $(\phi_n \colon \Gamma \to \Sym(X_n))$ is \emph{$\intervalset$-flexibly-close} to $(\psi_n \colon \Gamma \to \Sym(Y_n))$ if $(\phi_n)$ is very-flexibly-close to $(\psi_n)$ and
\begin{equation*}
\limsup_{n \rightarrow \infty}\frac{\lvert X_n \rvert}{\lvert Y_n \rvert}\in \intervalset \text{.}
\end{equation*}  

The group $\Gamma$ is \emph{$\intervalset$-flexibly-permutation-stable} ($\Perm_{\pintervalset}$-stable) (resp. \emph{$\intervalset$-flexibly-locally-permutatio\-n-stable} ($\Perm_{\pintervalset}^{\local}$-stable)) if for every almost-homomorphism $(\phi_n)$ there exists a sequence of homomorphisms (resp. partial-homomorphism) $(\psi_n)$ such that $(\phi_n)$ is $\intervalset$-flexibly-close to $(\psi_n)$. 

In the notation of the Introduction, $\Perm_{\pconstc}$-stability is shorthand for $\Perm_{\mkern-1mu [\constc,1]}$-stability and $\Perm_{\plin}$-stability is shorthand for $\Perm_{\mkern-3mu (0,1]}$-stability; similarly for the local versions. As previously stated, it is clear that $\Perm_{\mkern-4mu 0}$-stability is equivalent to $\Perm_{\pvf}$-stability and, similarly, $\Perm_{\mkern-4mu 0}^{\local}$-stability is equivalent to $\Perm_{\pvf}^{\local}$-stability.

\begin{lem} \label{usual-flex-def}
The group $\Gamma$ is $\Perm_{\mkern-4mu 1}$-stable (resp. $\Perm_{\mkern-4mu 1}^{\local}$-stable) if and only if $\Gamma$ is $\Perm_{\pflexible}$-stable (resp. $\Perm_{\pflexible}^{\local}$-stable).  
\end{lem}
\begin{proof}
It is clear $\Perm_{\pflexible}$-stability implies $\Perm_{\mkern-4mu 1}$-stability. Let us assume $\Gamma$ is $\Perm_{\mkern-4mu 1}$-stable, and fix an almost-homomorphism $(\phi_n \colon \Gamma \to \Sym(X_n))$. Choose increasing finite sets $E_m$ whose union is $\Gamma$. For each $m$, we claim that every sufficiently large $n$ admits a finite set $Y\supseteq X_n$ and a homomorphism $\psi \colon \Gamma \to \Sym(Y)$ such that 
\begin{equation} \label{equ_start}
\frac{\lvert X_n \rvert}{\lvert Y \rvert}>1-\frac1m \quad \text{and} \quad d_{X_n}(\phi_n(g), \psi(g)|_{X_n}) < \frac1m \quad\text{for every }g\in E_m\text{.}
\end{equation}
Otherwise, choose a subsequence $(\phi_{n_k})$ consisting entirely of indices where this fails for some fixed $m$. As $(\phi_{n_k})$ is an almost-homomorphism, there exists a sequence of homomorphisms that $(\phi_{n_k})$ is $\{1\}$-flexibly-close to by $\Perm_{\mkern-4mu 1}$-stability. Consequently, there is eventually some homomorphism in this sequence that satisfies equation (\ref{equ_start}), contradicting the choice of such a subsequence.

For each $m$ choose an integer $N_m$ such that equation (\ref{equ_start}) holds for all $n \geq N_m$ and $(N_m)$ is a strictly increasing sequence. For $N_m \leq n < N_{m+1}$ choose a homomorphism satisfying equation (\ref{equ_start}), and for $n < N_1$, choose an arbitrary homomorphism. These choices give a sequence of homomorphisms $(\psi_n)$ such that $(\phi_n)$ is flexibly-close to $(\psi_n)$. Thus $\Gamma$ is $\Perm_{\pflexible}$-stable.  The local case is completely analogous.     
\end{proof}

\subsection{Permutation-stability of finite-index subgroups} 

As previously mentioned, every finite-index subgroup of a $\Perm_{\pvf}$-stable group is $\Perm_{\pvf}$-stable \cite[Lemma 3.3]{IOANA2020108729}. We can apply the same ideas from the proof of this Lemma to our spectrum of stability. For an interval $\intervalset$ as in equation (\ref{intervalset_def}) and a constant $k \in \mathbb{N}$, define 
\begin{equation*}
\intervalset/k= \{ x\in [0,1] \mid kx \in \intervalset\} \cup [1/k,1]\text{.}
\end{equation*}
Thus $[\constc,1]/k=[\constc/k,1]$ and $(\constc,1]/k=(\constc/k,1]$.

\begin{lem} \label{findex-k}
Let $G$ be a finite-index subgroup of $\Gamma$ with index $k$. If $\Gamma$ is $\Perm_{\pintervalset}$-stable (resp. $\Perm_{\pintervalset}^{\local}$-stable), then $G$ is $\Perm_{\pintervalset/k}$-stable (resp. $\Perm_{\pintervalset/k}^{\local}$-stable).
\end{lem}
\begin{proof}
Suppose $\Gamma$ is $\Perm_{\pintervalset}$-stable. Let $(\phi_n \colon G \to \Sym(X_n))$ be an almost-homomorphism of $G$.  We will construct an almost-homomorphism of $\Gamma$. Fix a transversal $\sigma \colon \Gamma/G \to \Gamma$ such that $\sigma(G) = 1_\Gamma$ and $\sigma(hG) \in hG$. Define a function $c \colon \Gamma \times \Gamma/G \to G$ by 
\begin{equation*}
c(g, hG) = \sigma(ghG)^{-1} g \sigma(hG)\text{.} 
\end{equation*}
For each $n \in \mathbb{N}$, define the set $\tilde{X}_n = \Gamma/G \times X_n$, noting that $\lvert \tilde{X}_n \rvert = k \lvert X_n \rvert$. We define a sequence of maps $\tilde{\phi}_n \colon \Gamma \to \Sym(\tilde{X}_n)$ by
\begin{equation*}
\tilde{\phi}_n(g)  (hG, x) = \big(ghG, \phi_n(c(g, hG))  (x)\big)\text{.}
\end{equation*}
Observe that $\tilde{\phi}_n(gh)$ and $\tilde{\phi}_n(g)\tilde{\phi}_n(h)$ agree when restricted to acting on $\Gamma/G$. Therefore
\begin{equation*}
d_{\tilde{X}_n}(\tilde{\phi}_n(gh), \tilde{\phi}_n(g)\tilde{\phi}_n(h)) 
 = \frac{1}{k} \sum_{mG \in \Gamma/G} d_{X_n}\Big(\phi_n(c(gh, mG)), \phi_n(c(g, hmG))\phi_n(c(h, mG))\Big)\text{.}
\end{equation*}
The number of terms in this sum is finite since the index $[\Gamma : G] = k$ is finite. Since $(\phi_n)$ is an almost-homomorphism of $G$ and $c(gh, mG) = c(g, hmG)c(h, mG)$, it follows that 
\begin{equation*}
d_{\tilde{X}_n}(\tilde{\phi}_n(gh), \tilde{\phi}_n(g)\tilde{\phi}_n(h)) \to 0  \quad \text{as } n \to \infty
\end{equation*}
showing $(\tilde{\phi}_n)$ is an almost-homomorphism of $\Gamma$.

By the assumption that $\Gamma$ is $\Perm_{\pintervalset}$-stable, there exists a sequence of homomorphisms $(\psi_n \colon \Gamma \to \Sym(Y_n))$ such that $(\tilde{\phi}_n)$ is $\intervalset$-flexibly-close to $(\psi_n)$. Thus, for all $g \in \Gamma$,
\begin{equation*}
d_{\tilde{X}_n}(\tilde{\phi}_n(g), \psi_n(g)|_{\tilde{X}_n}) \to 0 \quad \text{as } n \to \infty \quad \text{and} \quad \limsup_{n \to \infty} \frac{\lvert \tilde{X}_n \rvert}{ \lvert Y_n \rvert } \in \intervalset \text{.}
\end{equation*}
Identify $X_n$ with the subset $\{G\} \times X_n \subseteq \tilde{X}_n$. For any $g \in G$, the action of $\tilde{\phi}_n(g)$ on $X_n$ agrees with $\phi_n(g)$. Therefore, for $g \in G$,
\begin{equation*}
d_{X_n}(\phi_n(g), \psi_n(g)|_{X_n}) \le \frac{\lvert \tilde{X}_n \rvert }{\lvert X_n \rvert } d_{\tilde{X}_n}(\tilde{\phi}_n(g), \psi_n(g)|_{\tilde{X}_n})
\end{equation*}
and since $\lvert \tilde{X}_n \rvert / \lvert X_n \rvert = k$ for all $n \in \mathbb{N}$, it follows that $(\phi_n)$ is very-flexibly-close to $(\psi_n|_G \colon G \to \Sym(Y_n))$. Finally,
\begin{equation*}
\limsup_{n \to \infty} \frac{\lvert X_n \rvert }{\lvert Y_n \rvert } = \frac{1}{k} \limsup_{n \to \infty} \frac{ \lvert \tilde{X}_n \rvert }{ \lvert Y_n \rvert } \in \intervalset/k
\end{equation*}
showing that $(\phi_n)$ is $\intervalset/k$-flexibly-close to $(\psi_n|_G)$. Consequently, $G$ is $\Perm_{\pintervalset/k}$-stable. The local case is completely analogous. 
\end{proof}

\begin{coroll} \label{findex-lin}
Every finite-index subgroup of a $\Perm_{\plin}$-stable (resp. $\Perm_{\plin}^{\local}$-stable) group is $\Perm_{\plin}$-stable (resp. $\Perm_{\plin}^{\local}$-stable).
\end{coroll}
\begin{proof}
Let $\intervalset=(0,1]$. Then $\intervalset/k = \intervalset$ for all $k \in \mathbb{N}$. Applying Lemma \ref{findex-k} gives us the desired result.     
\end{proof}

\subsection{Stability-challenges}

Recall that $\Gamma$ is a finitely-generated group presented as a quotient of a finitely generated free group $\mathbb{F}$ with quotient map $\pi \colon \mathbb{F} \twoheadrightarrow \Gamma$. We may assume we have chosen the free presentation $\pi \colon \mathbb{F} \twoheadrightarrow \Gamma$ such that $\mathbb{F}$ admits a finite basis $S = \{ s_1, ... ,s_m\}$ for which $\pi\vert_S$ is injective and $1_{\Gamma} \notin \pi(S)$. When clear, we will identify $\pi(S)$ with $S$.  We use $\Pr_{x \in X}$ to denote probability with respect to the uniform distribution on a finite set $X$.

Consider a pair of finite $\mathbb{F}$-sets $X$ and $Y$ such that $\lvert X \rvert \leq \lvert Y \rvert$. Let $\inj(X, Y)$ denote the set of all injective functions from $X$ into $Y$. For $i \in \inj(X, Y)$, define
\begin{equation*}
\|i\|_{\flex}=\frac{1}{\left|S\right|}
\sum_{s\in S} \Pr_{x\in X}\left(i\left(s\cdot x\right)\neq s\cdot i\left(x\right)\right)\text{.}
\end{equation*}
We define the \emph{flexible distance} (see \cite[equation (8)]{BeLuMo}) between X and Y as
\begin{equation*}
D(X, Y) = \min_{i \in \inj(X,Y)} \|i\|_{\flex} \text{.}
\end{equation*}
If $\lvert X \rvert = \lvert Y \rvert$, then the \emph{generator metric} \cite[Definition 3.10]{BeckerLubotzkyThom:2019} is defined by 
\begin{equation*}
d_{\gen}(X,Y)=D(X, Y)\text{.}
\end{equation*}

\begin{defn}
A \emph{stability-challenge} of $\Gamma$ is a sequence $(X_n)$ of finite $\mathbb{F}$-sets such that, for every $r \in \ker (\pi)$,
\begin{equation*}
 \Pr_{x\in X_n}\left(r\cdot x \neq x \right) \rightarrow 0 \quad \text{as } n \to \infty\text{.} 
\end{equation*} 
We say that $(X_n)$ is a \emph{local $\Gamma$-set} if, for every $r \in \ker (\pi)$, there exists $N \in \mathbb{N}$ such that 
\begin{equation*}
 \Pr_{x\in X_n}\left(r\cdot x \neq x \right) = 0 \quad \text{for all } n \ge N\text{.} 
\end{equation*}
\end{defn}

Recall there is a correspondence between $\Gamma$-sets and $\mathbb{F}$-sets for which $\ker (\pi)$ is contained in the kernel of the $\mathbb{F}$-action. If $(X_n)$ is a stability-challenge of $\Gamma$ such that $\limsup_{n \rightarrow \infty}\lvert X_n \rvert < \infty$ then $(X_n)$ is eventually a sequence of finite $\Gamma$-sets. Likewise, if $(X_n)$ is a local $\Gamma$-set and $\ker (\pi)$ is normally generated by a finite set then $(X_n)$ is eventually a sequence of finite $\Gamma$-sets.

\begin{defn} \label{trunc}
Let $(E_m)$ be a nested exhaustive sequence of finite subsets of $\ker (\pi)$; that is,
\begin{equation*}
E_1 \subseteq E_2 \subseteq \dots \subseteq \ker(\pi) \qquad \text{and} \qquad \ker (\pi) = \bigcup_{m \in \mathbb{N}} E_m\text{.}
\end{equation*}
Consider the groups $\Gamma_m = \mathbb{F}/\langle\langle E_m \rangle \rangle$. We will call the sequence $(\Gamma_m)$ a \emph{truncated approximation} of $\Gamma$.
\end{defn}

Note that each $\Gamma_m$ is finitely presented, and $(\Gamma_m)$ converges to $\Gamma$ in the space of marked groups associated to $\mathbb{F}$ (for example, see \cite[Section 3]{bradford2024local}). If $(X_n)$ is a local $\Gamma$-set, then, for each $m$, there exists $N \in \mathbb{N}$ such that $E_m$ is contained in the kernel of the $\mathbb{F}$-action on $X_n$ for every $n \geq N$. Therefore, $X_n$ can be identified with a $\Gamma_m$-set. If $\Gamma$ is finitely presented, then every truncated approximation of $\Gamma$ is eventually constant with value $\Gamma$.  

\begin{defn}
Let $(X_n)$ be a stability-challenge of $\Gamma$. A local $\Gamma$-set $(Y_n)$ is a \emph{very-flexible-local-solution} to $(X_n)$ if $\lvert X_n \rvert \leq \lvert Y_n \rvert$ for all $n \in \mathbb{N}$ and
\begin{equation*}
D\left(X_n,Y_n\right)\rightarrow 0 \quad \text{as } n \to \infty\text{.} 
\end{equation*}    
If, in addition, $(Y_n)$ is a sequence of $\Gamma$-sets, then $(Y_n)$ is a \emph{very-flexible-solution} to $(X_n)$.  
\end{defn}

Recall that, by the standard correspondence between group actions and permutation representations, every homomorphism $\phi \colon \Gamma \to \Sym(X)$ canonically endows $X$ with the structure of a $\Gamma$-set, and vice versa. This point of view will allow us to characterise stability in terms of stability-challenges rather than almost-homomorphisms. Before doing so, we need the following inequality for the restricted Hamming distance.

\begin{lem} \label{equal}
Let $X \subseteq Y$ be nonempty finite sets. Suppose $\sigma_1,\sigma_2 \in \Sym(X)$ and $\tau_1,\tau_2 \in \Sym(Y)$. Then 
\begin{equation*}
d_{X}(\sigma_1\sigma_2, (\tau_1\tau_2)|_{X}) \leq d_{X}(\sigma_1, \tau_1|_{X}) + d_{X}(\sigma_2, \tau_2|_{X})\text{.}
\end{equation*}
\end{lem}
\begin{proof}
Define the sets $E_1 = \{ x \in X \mid \sigma_1(x) \neq \tau_1(x) \}$, $E_2 = \{ x \in X \mid \sigma_2(x) \neq \tau_2(x) \}$, and $E_{12} = \{ x \in X \mid \sigma_1(\sigma_2(x)) \neq \tau_1(\tau_2(x)) \}$. We will show that
\begin{equation*}
E_{12} \subseteq E_2 \cup \sigma_2^{-1}(E_1)\text{.}
\end{equation*}
Let $x \in E_{12}$. Then $\sigma_1(\sigma_2(x)) \neq \tau_1(\tau_2(x))$. If $\sigma_2(x) \neq \tau_2(x)$, then $x \in E_2$. Suppose $\sigma_2(x) = \tau_2(x)$, and let $y = \sigma_2(x) = \tau_2(x)$. Since $\sigma_2 \in \Sym(X)$, we have $y \in X$. Since $\sigma_1(y) \neq \tau_1(y)$, we have $y \in E_1$, and so $x \in \sigma_2^{-1}(E_1)$. Since $\lvert \sigma_2^{-1}(E_1)\rvert = \lvert E_1 \rvert$, 
\begin{equation*}
\lvert E_{12} \rvert \le \lvert E_2 \cup \sigma_2^{-1}(E_1) \rvert \le \lvert E_2 \rvert + \lvert E_1 \rvert\text{.}
\end{equation*}
Dividing by $\lvert X \rvert$ gives the claimed inequality.
\end{proof}

\begin{thm} \label{equivalent-ways}
The group $\Gamma$ is $\Perm_{\pvf}$-stable (resp. $\Perm_{\pvf}^{\local}$-stable) if and only if every stability-challenge of $\Gamma$ admits a very-flexible-solution (resp. very-flexible-local-solution).
\end{thm}
\begin{proof}
We first consider the non-local case. We begin with the forward implication and assume that $\Gamma$ is $\Perm_{\pvf}$-stable. Fix a set-theoretic section $c \colon \Gamma \to \mathbb{F}$ such that $\pi \circ c = \text{id}_{\Gamma}$ with $c(1_\Gamma) = 1_{\mathbb{F}}$ and $c(\pi(s)) = s$ for all generators $s \in S$. 

Let $(X_n)$ be a stability-challenge of $\Gamma$. Each $\mathbb{F}$-set $X_n$ corresponds to a homomorphism $\rho_n \colon \mathbb{F} \to \Sym(X_n)$. We define maps $\phi_n \colon \Gamma \to \Sym(X_n)$ by $\phi_n(g) = \rho_n(c(g))$. We will verify that $(\phi_n)$ is an almost-homomorphism. For any $g, h \in \Gamma$, the element $r = c(g)c(h)c(gh)^{-1}$ lies in $\ker(\pi)$. By the definition of a stability-challenge, $\Pr_{x \in X_n}(r \cdot x \neq x) \to 0$. This is equivalent to $d_{X_n}(\rho_n(r), \text{id}_{X_n}) \to 0$. Because $\rho_n$ is a homomorphism, $\rho_n(r) = \phi_n(g)\phi_n(h)\phi_n(gh)^{-1}$, and the bi-invariance of the Hamming metric immediately yields $d_{X_n}(\phi_n(gh), \phi_n(g)\phi_n(h)) \to 0$.

Since $\Gamma$ is $\Perm_{\pvf}$-stable, there exist finite sets $Y_n$ with $X_n \subseteq Y_n$ and homomorphisms $\psi_n \colon \Gamma \to \Sym(Y_n)$ such that $d_{X_n}(\phi_n(g), \psi_n(g)|_{X_n}) \to 0$ for all $g \in \Gamma$. Each homomorphism $\psi_n$ naturally endows $Y_n$ with the structure of a finite $\Gamma$-set. We will show $(Y_n)$ is a very-flexible-solution to $(X_n)$. The inequality $\lvert X_n \rvert \le \lvert Y_n \rvert$ holds trivially. Let $\iota_n \in \inj(X_n, Y_n)$ be the natural inclusion map. Since $c(\pi(s)) = s$ for all $s \in S$, we have $\rho_n(s) = \phi_n(\pi(s))$. Therefore 
\begin{align*}
\|\iota_n\|_{\flex} 
& = \frac{1}{\lvert S \rvert} \sum_{s \in S} \Pr_{x \in X_n}(\iota_n(\rho_n(s)(x)) \neq \psi_n(\pi(s))(\iota_n(x))) \\
& = \frac{1}{\lvert S \rvert} \sum_{s \in S} \underbrace{d_{X_n}(\phi_n(\pi(s)), \psi_n(\pi(s))|_{X_n})}_{\to 0 \text{ as } n \to \infty}\text{.}
\end{align*}
Consequently, $D(X_n, Y_n) \le \|\iota_n\|_{\flex} \to 0$, proving $(Y_n)$ is a very-flexible-solution to $(X_n)$.

We will now prove the backward direction and suppose every stability-challenge of $\Gamma$ admits a very-flexible-solution. Let $(\phi_n \colon \Gamma \to \Sym(X_n))$ be an almost-homomorphism of $\Gamma$. We define an $\mathbb{F}$-action on $X_n$ by uniquely extending the map on the basis $s \mapsto \phi_n(\pi(s))$ to a homomorphism $\rho_n \colon \mathbb{F} \to \Sym(X_n)$. We will show this turns $(X_n)$ into a stability-challenge. Since $(\phi_n)$ is an almost-homomorphism, the triangle inequality gives that, for any $g_i \in \Gamma$,
\begin{equation} \label{alm}
d_{X_n}(\phi_n(g_1g_2...g_m), \phi_n(g_1)\phi_n(g_2)...\phi_n(g_m)) \to 0 \quad \text{as } n \to \infty
\end{equation}
and by the bi-invariance of the Hamming metric,
\begin{equation*}
d_{X_n}(\phi_n(1_\Gamma), \text{id}_{X_n})= \underbrace{d_{X_n}(\phi_n(1_\Gamma)\phi_n(1_\Gamma), \phi_n(1_\Gamma))}_{\to 0 \text{ as } n \to \infty}
\end{equation*}
as well as, for all $g \in \Gamma$,
\begin{equation} \label{inv}
d_{X_n}(\phi_n(g^{-1}), \phi_n(g)^{-1})= \underbrace{d_{X_n}(\phi_n(g^{-1})\phi_n(g), \text{id}_{X_n})}_{\to 0 \text{ as } n \to \infty}\text{.}
\end{equation}
Applying the properties in equations (\ref{alm}) and (\ref{inv}) to a word $r \in \ker(\pi)$ shows 
\begin{equation*}
d_{X_n}(\phi_n(\pi(r)), \rho_n(r)) \to 0 \quad \text{as } n \to \infty\text{.}
\end{equation*}
Since $r \in \ker(\pi)$, we have $\pi(r) = 1_\Gamma$. The triangle inequality thus implies 
\begin{equation*}
\Pr_{x\in X_n}\left(r\cdot x \neq x \right) = \underbrace{d_{X_n}(\rho_n(r), \text{id}_{X_n})}_{\to 0 \text{ as } n \to \infty}\text{.}
\end{equation*}
Hence, $(X_n)$ is a stability-challenge.

By assumption, there exists a very-flexible-solution $(Y_n)$ to $(X_n)$, which consists of $\Gamma$-sets, corresponding to a sequence of homomorphisms $\psi_n \colon \Gamma \to \Sym(Y_n)$. The condition $D(X_n, Y_n) \to 0$ guarantees the existence of injections $i_n \colon X_n \hookrightarrow Y_n$ such that $\|i_n\|_{\flex} \to 0$. By identifying $X_n$ with its image $i_n(X_n)$, we may assume without loss of generality that $X_n \subseteq Y_n$ and that $i_n$ is the inclusion map. Since $\|i_n\|_{\flex} \to 0$, for all $s \in S$,
\begin{equation*}
d_{X_n}(\phi_n(\pi(s)), \psi_n(\pi(s))|_{X_n})= \underbrace{d_{X_n}(\rho_n(s), \psi_n(\pi(s))|_{X_n})}_{\to 0 \text{ as } n \to \infty}\text{.}
\end{equation*}
By the property in equation (\ref{inv}) and the triangle inequality, for all $x \in \pi(S)^{\pm1}$,
\begin{equation*}
d_{X_n}(\phi_n(x), \psi_n(x)|_{X_n}) \to 0 \quad \text{as } n \to \infty\text{.}
\end{equation*}
Let $g \in \Gamma$. Then $g = x_1x_2...x_m$ for some $x_i \in \pi(S)^{\pm1}$. Applying Lemma \ref{equal} repeatedly gives
\begin{equation*}
  d_{X_n}(\phi_n(x_1)...\phi_n(x_m), (\psi_n(x_1)...\psi_n(x_m))|_{X_n}) \leq  \sum_{i=1}^{m}  d_{X_n}(\phi_n(x_i),\psi_n(x_i)|_{X_n})
\end{equation*}
and by the property in equation (\ref{alm}),
\begin{equation*}
d_{X_n}(\phi_n(g), \psi_n(g)|_{X_n}) \to 0 \quad \text{as } n \to \infty
\end{equation*}
proving $\Gamma$ is $\Perm_{\pvf}$-stable.

The local case is proved the same way, with the following observations. For the forward direction, if $(\psi_n \colon \Gamma \to \Sym(Y_n))$ is a partial-homomorphism then the sequence of $\mathbb{F}$-sets $(Y_n)$, defined by $s \cdot y = (\psi_n \circ\pi(s))(y)$ for all $s \in S$, is a local $\Gamma$-set. For the backward direction, if $(Y_n)$ is a local $\Gamma$-set with corresponding homomorphisms $(\rho_n \colon \mathbb{F} \to \Sym(Y_n))$ then the sequence of maps $(\psi_n \colon \Gamma \to \Sym(Y_n))$ defined by $\psi_n(g)=\rho_n(c(g))$ is a partial-homomorphism.  
\end{proof}

We now give the corresponding characterisations for the other notions in the stability spectrum.

\begin{defn}
Let $\intervalset$ be an interval as in equation (\ref{intervalset_def}). Let $(X_n)$ be a stability-challenge of $\Gamma$ with very-flexible-solution (resp. very-flexible-local-solution) $(Y_n)$.
\begin{itemize}
\item[\textup{(i)}] The sequence $(Y_n)$ is an \emph{$\intervalset$-flexible-solution} (resp. \emph{$\intervalset$-flexible-local-solution}) to $(X_n)$ if  
\begin{equation*}
\limsup_{n \rightarrow \infty}\frac{\lvert X_n \rvert}{\lvert Y_n \rvert}\in \intervalset\text{.}
\end{equation*}
\item[\textup{(ii)}] The sequence $(Y_n)$ is a \emph{flexible-solution} (resp. \emph{flexible-local-solution}) to $(X_n)$ if
\begin{equation*}
\frac{\lvert X_n \rvert}{\lvert Y_n \rvert} \rightarrow 1 \quad \text{as } n \rightarrow \infty\text{.}
\end{equation*}
\item[\textup{(iii)}] The sequence $(Y_n)$ is a \emph{solution} (resp. \emph{local-solution}) to $(X_n)$ if $\lvert X_n \rvert = \lvert Y_n \rvert$ for all $n \in \mathbb{N}$.
\end{itemize}
\end{defn}

\begin{lem} \label{the_rest}
Let $\Gamma$ be a finitely generated group, and $\intervalset$ an interval as in equation (\ref{intervalset_def}).
\begin{itemize}
\item[\textup{(i)}] The group $\Gamma$ is $\Perm_{\pintervalset}$-stable (resp. $\Perm_{\pintervalset}^{\local}$-stable) if and only if every stability-challenge of $\Gamma$ admits an $\intervalset$-flexible-solution (resp. $\intervalset$-flexible-local-solution).
\item[\textup{(ii)}] The group $\Gamma$ is $\Perm_{\pflexible}$-stable (resp. $\Perm_{\pflexible}^{\local}$-stable) if and only if every stability-challenge of $\Gamma$ admits a flexible-solution (resp. flexible-local-solution).
\item[\textup{(iii)}] The group $\Gamma$ is $\Perm$-stable (resp. $\Perm^{\local}$-stable) if and only if every stability-challenge of $\Gamma$ admits a solution (resp. local-solution).
\end{itemize}
\end{lem}
\begin{proof}
The constructions in the proof of Theorem \ref{equivalent-ways} preserve the cardinalities of $X_n$ and $Y_n$ when passing between stability challenges and almost homomorphisms in either direction. Therefore, the proof of Theorem \ref{equivalent-ways} applies to all three cases.  
\end{proof}

\section{IRSs and types of cosofic-stability} \label{IRS_section}

We now expand on the definitions concerning IRSs that were introduced in the Introduction. Let $\pow(\Gamma) = \{0,1\}^\Gamma$ be the power set of $\Gamma$, equipped with the Tychonoff product topology. By Tychonoff’s theorem, this space is compact. This space is also metrisable in the following way. Fix an enumeration $(g_n)$ of $\Gamma$, allowing repetitions when $\Gamma$ is finite. Define the metric by 
\begin{equation*}
d_{\pow(\Gamma)}(A,B) = \sum_{n=1}^\infty \frac{\mathrm{1}_{A \triangle B}(g_n)}{2^n}\quad \text{for any } A,B \in \pow(\Gamma)
\end{equation*} 
where $\mathrm{1}_{A \triangle B}$ denotes the indicator function for the symmetric difference of $A$ and $B$. 

Recall $\Sub(\Gamma)$ denotes the set of subgroups of $\Gamma$, equipped with the Chabauty topology. This agrees with the subspace topology inherited from $\pow(\Gamma)$. This subspace is closed and hence compact. The group $\Gamma$ acts on $\pow(\Gamma)$ by conjugation, and $\Sub(\Gamma)$ is invariant under this action. Let $\Sub_{\findex}(\Gamma)$ be the subspace of $\Sub(\Gamma)$ consisting of the finite-index subgroups of $\Gamma$.

We will use $B_{\Gamma}(r)$ to denote the closed ball of radius $r$ around the identity in the word metric induced by $\pi (S)$ on $\Gamma$. For any subset $W \subseteq \Gamma$ and integer $r \geq 0$, let 
\begin{equation*}
C_{r,W}=\left\{ H\leq \Gamma\mid H\cap B_{\Gamma}\left(r\right)=W\cap B_{\Gamma}\left(r\right)\right\}\text{.}
\end{equation*}
Sets of the form $C_{r,W}$ are clopen in $\Sub(\Gamma)$ and, since they are determined by a finite radius, the family of all such sets forms a countable basis for $\Sub(\Gamma)$. We will denote this family by $\mathcal{Z}(\Gamma)$ and call its elements \emph{cylinder sets}.

Recall $\prme(\Gamma)$ is the space of Borel probability measures on $\Sub(\Gamma)$ equipped with the weak-$*$ topology. It is clear that $\prme(\Gamma)$ is convex, and by the Riesz--Markov and Banach--Alaoglu Theorems $\prme(\Gamma)$ is compact. By the Portmanteau Theorem \cite[Theorems 2.1 and 2.2]{billingsley2013convergence} we can use the countable clopen basis $\mathcal{Z}(\Gamma)$ to characterise convergence. Let $\mu \in \prme(\Gamma)$, and let $(\mu_n)$ be a sequence in $\prme(\Gamma)$. Then,
\begin{equation*}
\mu_n \xrightarrow[n \to \infty]{} \mu \quad \text{ if and only if } \quad\mu_n(C_{r,W}) \xrightarrow[n \to \infty]{} \mu(C_{r,W}) \text{ for all }C_{r,W} \in \mathcal{Z}(\Gamma) \text{.}
\end{equation*}
The space $\prme(\Gamma)$ is metrisable in the following way. Since each cylinder set $C_{r,W}$ is determined by the finite set $W\cap B_{\Gamma}\left(r\right)$  we can fix an enumeration $(C_n)$ of $\mathcal{Z}(\Gamma)$, allowing repetitions when $\mathcal{Z}(\Gamma)$ is finite. Define the metric by  
\begin{equation*}
d_{\prme(\Gamma)}(\mu,\nu) = \sum_{n=1}^\infty\frac{|\mu(C_n) - \nu(C_n)|}{2^n} \quad \text{for any }  \mu,\nu \in \prme(\Gamma)\text{.}
\end{equation*}

\begin{defn} \label{supp_def_mu}
The \emph{support} of a measure $\mu \in \prme(\Gamma)$ is defined by 
\begin{equation*}
\supp(\mu) = \{ H \in \Sub(\Gamma) \mid \mu(U)>0\text{ for every open neighbourhood } U \text{ of } H \}\text{.}
\end{equation*}
We say that $\mu$ is \emph{finitely supported} if $\supp(\mu)$ is finite.
\end{defn}
Recall that a finite-index probability measure of $\Gamma$ is an atomic measure in $\prme(\Gamma)$ whose atoms are finite-index subgroups of $\Gamma$. We denote the set of such measures by $\prme_{\findex}(\Gamma)$. Since $\Gamma$ is finitely generated, $\Sub_{\findex}(\Gamma)$ is countable, and hence      
\begin{equation*}
\prme_{\findex}(\Gamma)=\{\mu \in \prme(\Gamma) \mid \mu(\Sub_{\findex}(\Gamma))=1\}\text{.}
\end{equation*}
We write $\prme_{\cogen}(\Gamma)$ for its closure. The set $\prme_{\findex}(\Gamma)$ is convex, and consequently $\prme_{\cogen}(\Gamma)$ is convex and compact.     

\begin{lem} \label{co_alt_set}
The group $\Gamma$ satisfies
\begin{equation*}
\prme_{\cogen}(\Gamma) = \left\{ \mu \in \prme(\Gamma) \mid \supp(\mu) \subseteq \overline{\Sub_{\findex}(\Gamma)}\right\}\text{.}
\end{equation*}
\end{lem}
\begin{proof}
Let $K = \overline{\Sub_{\findex}(\Gamma)}$. Since $K$ is closed, a measure $\mu \in \prme(\Gamma)$ satisfies $\mu(K)=1$ if and only if $\supp(\mu) \subseteq K$, and the Portmanteau Theorem \cite[Theorem 2.1]{billingsley2013convergence} implies that $\{ \mu \in \prme(\Gamma) \mid  \mu(K)=1\}$ is closed. This set contains $\prme_{\findex}(\Gamma)$, and therefore contains $\prme_{\cogen}(\Gamma)$.

Conversely, for every $H \in K$, there exists a sequence $H_n \in \Sub_{\findex}(\Gamma)$ converging to $H$. Thus $\delta_{H_n} \to \delta_{H}$, so $\delta_{H} \in \prme_{\cogen}(\Gamma)$. By convexity, every finitely supported probability measure on $K$ belongs to $\prme_{\cogen}(\Gamma)$. Such measures are dense in the space of probability measures on $K$ by \cite[Theorem 15.10]{aliprantis2006infinite}. Since $\prme_{\cogen}(\Gamma)$ is closed, the result follows.  
\end{proof}

For each $g \in \Gamma$, define the homeomorphism 

\begin{equation*}
c_g \colon \Sub(\Gamma)\to\Sub(\Gamma)\text{,}\qquad c_g(H)=gHg^{-1}\text{.}
\end{equation*}
This conjugation action gives rise to a corresponding push-forward action of $\Gamma$ on $\prme(\Gamma)$. For each $g \in \Gamma$ define the homeomorphism $(c_g)_* \colon \prme(\Gamma) \to \prme(\Gamma)$ by  
\begin{equation*}
\big((c_g)_*\mu\big)(A)=\mu\big(c_g^{-1}(A)\big) \quad \text{for every Borel set } A \subseteq \Sub(\Gamma)\text{.}
\end{equation*}
Recall that the IRSs of $\Gamma$ are the elements of the set 
\begin{equation*}
\IRS(\Gamma) = \{ \mu \in \prme(\Gamma)  \mid (c_g)_*\mu=\mu\ \text{for all }g\in \Gamma \}\text{.} 
\end{equation*}
This makes it clear that $\IRS(\Gamma)$ is convex and compact. We can also see that the set of finite-index IRSs, denoted by $\IRS_{\findex}(\Gamma)=\prme_{\findex}(\Gamma) \cap \IRS(\Gamma)$, is convex, and its closure $\IRS_{\cogen}(\Gamma)$ is convex and compact. Recall the elements of $\IRS_{\cogen}(\Gamma)$ are the IRSs of $\Gamma$ that are cosofic in $\Gamma$.

Consider any normal subgroup $N$ of $\mathbb{F}$. The preimage under the natural quotient map of $\mathbb{F}/N$ embeds $\Sub(\mathbb{F}/N)$ into $\Sub(\mathbb{F})$. This allows us to identify $\Sub(\mathbb{F}/N)$ with the compact subset $\{H\in\Sub(\mathbb F)\mid N\leq H\}$ of $\Sub(\mathbb{F})$, and to identify $\prme(\mathbb{F}/N)$ with the convex and compact subset $\{ \mu \in \prme(\mathbb{F}) \mid \mu(\Sub(\mathbb{F}/N))=1 \}$ of $\prme(\mathbb{F})$. More specifically, for $\Gamma$, there is an embedding of $\Sub(\Gamma)$ into $\Sub(\mathbb{F})$ defined by 
\begin{equation*}
\iota \colon \Sub(\Gamma) \hookrightarrow\Sub(\mathbb{F})\text{,} \qquad \iota(H)=\pi^{-1}(H)
\end{equation*}
which gives rise to a corresponding push-forward embedding $\iota_* \colon \prme(\Gamma) \hookrightarrow \prme(\mathbb{F})$ defined by 
\begin{equation*}
(\iota_*\mu)(A)=\mu \left(\iota^{-1}(A) \right) \quad \text{for every Borel set } A \subseteq \Sub(\mathbb{F})\text{.}
\end{equation*} 
Hence, for any truncated approximation $(\Gamma_m)$ of $\Gamma$ (recall Definition \ref{trunc}), we have the embeddings $\Sub(\Gamma) \subseteq \ldots \subseteq \Sub(\Gamma_{2}) \subseteq \Sub(\Gamma_{1}) \subseteq \Sub(\mathbb{F})$ and $\prme(\Gamma) \subseteq \ldots \subseteq \prme(\Gamma_{2}) \subseteq \prme(\Gamma_{1}) \subseteq \prme(\mathbb{F})$. Since the preimage of a finite-index subgroup under a homomorphism is also finite-index, we get the same nested sequence of embeddings for the finite-index probability measures and their closures. Equivariance of these embeddings also gives nested sequences of IRSs, finite-index IRSs, and their closures.

\subsection{Locally-cosofic IRS}

Define the set $\IRS_{\cogen}^{\local}(\Gamma)$ (resp. $\prme_{\cogen}^{\local}(\Gamma)$) as the set of all $\mu \in \IRS(\Gamma)$ (resp. $ \mu \in \prme(\Gamma)$) such that for every finite subset $E \subseteq \ker(\pi)$ we have $\mu \in \IRS_{\cogen}(\mathbb{F}/ \langle \langle E \rangle \rangle)$ (resp. $ \mu \in \prme_{\cogen}(\mathbb{F}/ \langle \langle E \rangle \rangle)$). An IRS in $\IRS_{\cogen}^{\local}(\Gamma)$ is called \emph{locally-cosofic} in $\Gamma$.

\begin{lem} \label{indep_local}
The subspaces $\prme_{\cogen}^{\local}(\Gamma)$ and $\IRS_{\cogen}^{\local}(\Gamma)$ are convex and compact. Moreover, for every truncated approximation $(\Gamma_m)$ of $\Gamma$, we have 
\begin{equation*}
\prme_{\cogen}^{\local}(\Gamma)= \left( \bigcap_{m \in \mathbb{N}}\prme_{\cogen}(\Gamma_m) \right)\cap \prme(\Gamma) \quad \text{and} \quad \IRS_{\cogen}^{\local}(\Gamma)= \left( \bigcap_{m \in \mathbb{N}}\IRS_{\cogen}(\Gamma_m) \right)\cap \IRS(\Gamma)\text{.}
\end{equation*}
\end{lem}
\begin{proof}
Let $(E_m)$ be a nested exhaustive sequence of finite subsets of $\ker (\pi)$ corresponding to the truncated approximation $(\Gamma_m)$ of $\Gamma$. Then for any finite subset $E \subseteq \ker(\pi)$ we have $E \subseteq E_n$ for all sufficiently large $n$. Therefore $\prme_{\cogen}(\Gamma_n) \subseteq \prme_{\cogen}(\mathbb{F}/ \langle \langle E \rangle \rangle)$ and $\IRS_{\cogen}(\Gamma_n)  \subseteq \IRS_{\cogen}(\mathbb{F}/ \langle \langle E \rangle \rangle) $ for all sufficiently large $n$, and thus    
\begin{equation*}
\prme_{\cogen}^{\local}(\Gamma)= \left( \bigcap_{m \in \mathbb{N}}\prme_{\cogen}(\Gamma_m) \right)\cap \prme(\Gamma) \quad \text{and} \quad \IRS_{\cogen}^{\local}(\Gamma)= \left( \bigcap_{m \in \mathbb{N}}\IRS_{\cogen}(\Gamma_m) \right)\cap \IRS(\Gamma)\text{.}
\end{equation*}
The subspaces $\prme_{\cogen}^{\local}(\Gamma)$ and $\IRS_{\cogen}^{\local}(\Gamma)$ are intersections of closed subspaces of a compact space. They are therefore closed, and hence compact. They are also intersections of convex subsets, and hence are convex. 
\end{proof}

\begin{lem} \label{local_alt}
Let $\mu \in \prme(\mathbb{F})$.
\begin{itemize}
\item[\textup{(i)}] Suppose $\mu \in \prme_{\cogen}^{\local}(\Gamma)$ (resp. $\mu \in \IRS_{\cogen}^{\local}(\Gamma)$). Then $\mu \in \prme(\Gamma)$ (resp. $\mu \in \IRS(\Gamma)$), and for every truncated approximation $(\Gamma_m)$ of $\Gamma$ there exists a sequence of measures $(\mu_m)$ in $\prme(\mathbb{F})$ converging to $\mu$ such that $\mu_m \in \prme_{\findex}(\Gamma_m)$ (resp. $\mu_m \in \IRS_{\findex}(\Gamma_m)$) for each $m \in \mathbb{N}$.  
\item[\textup{(ii)}] Suppose $\mu \in \prme(\Gamma)$ (resp. $\mu \in \IRS(\Gamma)$), and there exist a truncated approximation $(\Gamma_m)$ of $\Gamma$ and a sequence of measures $(\mu_m)$ in $\prme(\mathbb{F})$ converging to $\mu$ such that $\mu_m \in \prme_{\findex}(\Gamma_m)$ (resp. $\mu_m \in \IRS_{\findex}(\Gamma_m)$) for each $m \in \mathbb{N}$. Then $\mu \in \prme_{\cogen}^{\local}(\Gamma)$ (resp. $\mu \in \IRS_{\cogen}^{\local}(\Gamma)$). 
\end{itemize}
\end{lem}
\begin{proof}
We first prove \textup{(i)}. Suppose $\mu \in \prme_{\cogen}^{\local}(\Gamma)$. By Lemma \ref{indep_local},  for every truncated approximation $(\Gamma_m)$ of $\Gamma$ we have
\begin{equation*}
    \mu \in \left( \bigcap_{m \in \mathbb{N}}\prme_{\cogen}(\Gamma_m) \right)\cap \prme(\Gamma)\text{.}
\end{equation*}
Then $\mu$ is a limit of finite-index probability measures of $\Gamma_m$ for all $m \in \mathbb{N}$. By a diagonal argument we can find a sequence of measures $(\mu_m)$ converging to $\mu$ such that $\mu_m \in \prme_{\findex}(\Gamma_m)$ for all $m \in \mathbb{N}$. The IRS case is completely analogous.

We now prove \textup{(ii)}. Suppose $\mu \in \prme(\Gamma)$ (resp. $\mu \in \IRS(\Gamma)$), and there exist a truncated approximation $(\Gamma_m)$ of $\Gamma$ and a sequence of measures $(\mu_m)$ in $\prme(\mathbb{F})$ converging to $\mu$ such that $\mu_m \in \prme_{\findex}(\Gamma_m)$ (resp. $\mu_m \in \IRS_{\findex}(\Gamma_m)$) for each $m \in \mathbb{N}$. Since $\prme_{\findex}(\Gamma_{m+1}) \subseteq \prme_{\findex}(\Gamma_m)$ for every $m \in \mathbb{N}$, for each fixed $M \in \mathbb{N}$ we have $\mu_m \in \prme_{\findex}(\Gamma_M)$ whenever $m \geq M$. Therefore $\mu \in \prme_{\cogen}(\Gamma_M)$ for every $M \in \mathbb{N}$. By Lemma \ref{indep_local}, $\mu \in \prme_{\cogen}^{\local}(\Gamma)$. The IRS case is completely analogous.
\end{proof}

\subsection{Cosofic-stability}

To prove Theorems \ref{main}, \ref{alpha-stab}, and \ref{face-main}, we introduce another type of stability, which we call cosofic-stability. Sections \ref{vfs_section} and \ref{spectrum_section} will show that each type of permutation-stability implies the corresponding type of cosofic-stability (Theorem \ref{forward_I}), and that the two types are equivalent in the amenable case (Theorem \ref{I_am_case}).

\begin{defn}
The group $\Gamma$ is \emph{cosofic-stable} ($\coso$-stable) (resp. locally-cosofic-stable ($\coso^{\local}$-stable)) if every IRS of $\Gamma$ that is cosofic in $\mathbb{F}$ is also cosofic (resp. locally-cosofic) in $\Gamma$, that is, if 
\begin{equation*}
 \IRS_{\coF}(\Gamma) = \IRS_{\cogen}(\Gamma) \quad \text{(resp. } \IRS_{\coF}(\Gamma) = \IRS_{\cogen}^{\local}(\Gamma)\text{).}
\end{equation*}
The group $\Gamma$ is \emph{very-flexibly-cosofic-stable} ($\coso_{\vf}$-stable) (resp. \emph{very-flexibly-locally-cosofic-stable} ($\coso_{\vf}^{\local}$-stable)) if 
\begin{equation*}
\IRS_{\coF}(\Gamma) \subseteq \prme_{\cogen}(\Gamma) \quad \text{(resp. } \IRS_{\coF}(\Gamma) \subseteq \prme_{\cogen}^{\local}(\Gamma)\text{).}
\end{equation*}
\end{defn}

Let us introduce a spectrum of cosofic-stability between $\coso$-stability and $\coso_{\vf}$-stability, as well as for the local case. Define $\IRS_{[0,1]}(\Gamma) = \IRS_{\coF}(\Gamma) \cap \prme_{\cogen}(\Gamma)$ (and $\IRS_{[0,1]}^{\local}(\Gamma) = \IRS_{\coF}(\Gamma) \cap \prme_{\cogen}^{\local}(\Gamma)$). Let $\intervalset$ be an interval as in equation (\ref{intervalset_def}), with $\intervalset \neq [0,1]$. Define $\IRS_{\intervalset}(\Gamma)$ (resp. $\IRS_{\intervalset}^{\local}(\Gamma)$) as the set of all $\mu \in \IRS_{\coF}(\Gamma)$ such that there exist $\lambda \in \IRS_{\coF}(\Gamma)$ and $t \in \intervalset$ such that $t\mu+(1-t)\lambda \in \IRS_{\cogen}(\Gamma)$ (resp. $t\mu+(1-t)\lambda \in \IRS_{\cogen}^{\local}(\Gamma)$). It is clear that $\IRS_{\intervalset}(\Gamma) \subseteq \IRS_{\coF}(\Gamma)$ and $\IRS_{\intervalset}^{\local}(\Gamma) \subseteq \IRS_{\coF}(\Gamma)$ for every $\intervalset$.

As in the Introduction, we write $\IRS_{\constc}(\Gamma)$ for $\IRS_{[\constc,1]}(\Gamma)$ (and $\IRS_{\constc}^{\local}(\Gamma)$ for $\IRS_{[\constc,1]}^{\local}(\Gamma)$). We will use $\IRS_{\lin}(\Gamma)$ to denote $\IRS_{(0,1]}(\Gamma)$ (and $\IRS_{\lin}^{\local}(\Gamma)$ to denote $\IRS_{(0,1]}^{\local}(\Gamma)$). Note that $\IRS_{\{1\}}(\Gamma)$ equals $\IRS_{\cogen}(\Gamma)$ (and $\IRS_{\{1\}}^{\local}(\Gamma)$ equals $\IRS_{\cogen}^{\local}(\Gamma)$). 

For $\constc \in (0,1]$, we have the following inclusions:
\[
\begin{array}{ccccccc}
    \IRS_{\cogen}(\Gamma) & \subseteq & \IRS_{\constc}(\Gamma) & \subseteq & \IRS_{\lin}(\Gamma) & \subseteq & \prme_{\cogen}(\Gamma) \\[1ex]
    \rotatebox{90}{$\supseteq$} & & \rotatebox{90}{$\supseteq$} & & \rotatebox{90}{$\supseteq$} & & \rotatebox{90}{$\supseteq$} \\[1.5ex]
    \IRS_{\cogen}^{\local}(\Gamma) & \subseteq & \IRS_{\constc}^{\local}(\Gamma) & \subseteq & \IRS_{\lin}^{\local}(\Gamma) & \subseteq & \prme_{\cogen}^{\local}(\Gamma)
\end{array}
\]
\begin{defn} \label{I_C_stab}
Let $\intervalset$ be an interval as in equation (\ref{intervalset_def}). The group $\Gamma$ is \emph{$\intervalset$-flexibly-cosofic-stable} ($\coso_{\intervalset}$-stable) (resp. \emph{$\intervalset$-flexibly-locally-cosofic-stable} ($\coso_{\intervalset}^{\local}$-stable)) if 
\begin{equation*}
\IRS_{\coF}(\Gamma) = \IRS_{\intervalset}(\Gamma) \quad \text{(resp. } \IRS_{\coF}(\Gamma) = \IRS_{\intervalset}^{\local}(\Gamma)\text{).}
\end{equation*} 
\end{defn}

We use \emph{$\constc$-flexibly-cosofic-stable} ($\coso_{\constc}$-stable) (resp. \emph{$\constc$-flexibly-locally-cosofic-stable} ($\coso_{\constc}^{\local}$-stable)) to mean $\coso_{[\constc,1]}$-stable (resp. $\coso_{[\constc,1]}^{\local}$-stable), and \emph{linearly-flexibly-cosofic-stable} ($\coso_{\lin}$-stable) (resp. \emph{linearly-flexibly-locally-cosofic-stable} ($\coso_{\lin}^{\local}$-stable)) to mean $\coso_{(0,1]}$-stable (resp. $\coso_{(0,1]}^{\local}$-stable). Note that $\coso$-stability is the same as $\coso_{1}$-stability and $\coso_{\vf}$-stability is the same as $\coso_{0}$-stability (similarly, $\coso^{\local}$-stability is the same as $\coso_{1}^{\local}$-stability and $\coso_{\vf}^{\local}$-stability is the same as $\coso_{0}^{\local}$-stability). The following Lemma shows that the sets appearing in Definition \ref{I_C_stab}, and hence the stability properties defined there, are independent of the chosen free presentation.

\begin{lem}
For $\mu \in \prme(\Gamma)$, membership in each of the sets $\IRS_{\coF}(\Gamma)$, $\prme_{\cogen}^{\local}(\Gamma)$ and $\IRS_{\cogen}^{\local}(\Gamma)$ is independent of the choice of finitely generated free presentation $\pi \colon \mathbb{F} \twoheadrightarrow \Gamma$.
\end{lem}
\begin{proof}
Let $\pi_1 \colon \mathbb{F}_1 \twoheadrightarrow \Gamma$ and $\pi_2 \colon \mathbb{F}_2 \twoheadrightarrow \Gamma$ be two epimorphisms from finitely generated free groups. We will denote their respective embeddings of subgroup spaces as $\iota_1 \colon \Sub(\Gamma) \to \Sub(\mathbb{F}_1)$ and $\iota_2 \colon \Sub(\Gamma) \to \Sub(\mathbb{F}_2)$, and their respective embeddings of probability measures as $(\iota_1)_* \colon \prme(\Gamma) \hookrightarrow \prme(\mathbb{F}_1)$ and $(\iota_2)_* \colon \prme(\Gamma) \hookrightarrow \prme(\mathbb{F}_2)$.

Because $\mathbb{F}_1$ is freely generated by a finite set $S_1$, for each $s \in S_1$ we can choose a word $w_s \in \mathbb{F}_2$ such that $\pi_2(w_s) = \pi_1(s)$. The unique extension of such a map defines a group homomorphism $\phi \colon \mathbb{F}_1 \to \mathbb{F}_2$ that satisfies $\pi_2 \circ \phi = \pi_1$. This homomorphism induces a continuous preimage map on the subgroup spaces, that is $\phi^* \colon \Sub(\mathbb{F}_2) \to \Sub(\mathbb{F}_1)$ defined by $\phi^*(H) = \phi^{-1}(H)$. For any subgroup $K \in \Sub(\Gamma)$,
\begin{equation*}
\phi^*(\iota_2(K)) = \phi^{-1}(\pi_2^{-1}(K)) = (\pi_2 \circ \phi)^{-1}(K) = \pi_1^{-1}(K) = \iota_1(K)
\end{equation*}
and so $\phi^* \circ \iota_2 = \iota_1$. The map $\phi^*$ gives rise to a corresponding continuous push-forward $\varphi \colon \prme(\mathbb{F}_2) \to \prme(\mathbb{F}_1)$ defined by $\varphi(\mu)(A) = \mu((\phi^*)^{-1}(A))$ for every Borel set $ A \subseteq \Sub(\mathbb{F}_1)$. For any $\mu \in \prme(\Gamma)$, 
\begin{equation*}
\varphi((\iota_2)_*\mu)(A)= \mu((\phi^* \circ \iota_2)^{-1}(A))= \mu(\iota_1^{-1}(A))=((\iota_1)_*\mu)(A)
\end{equation*}
and so $\varphi \circ (\iota_2)_* = (\iota_1)_*$. Since the preimage of a finite-index subgroup under a homomorphism has finite-index, we have $\phi^*(\Sub_{\findex}(\mathbb{F}_2)) \subseteq \Sub_{\findex}(\mathbb{F}_1)$ and consequently $\varphi (\prme_{\findex}(\mathbb{F}_2)) \subseteq \prme_{\findex}(\mathbb{F}_1)$. Since $\varphi$ is continuous, we have $\varphi (\prme_{\cogen}(\mathbb{F}_2)) \subseteq \prme_{\cogen}(\mathbb{F}_1)$. 

Suppose $\mu \in \prme(\Gamma)$ is cosofic in $\mathbb{F}_2$. Then $(\iota_2)_*\mu \in \prme_{\cogen}(\mathbb{F}_2)$ and $\varphi((\iota_2)_*\mu) \in \prme_{\cogen}(\mathbb{F}_1)$. Since $\varphi((\iota_2)_*\mu)=(\iota_1)_*\mu$ the measure $\mu$ is cosofic in $\mathbb{F}_1$. By symmetry, membership in $\IRS_{\coF}(\Gamma)$ is independent of the choice of finitely generated free presentation $\pi \colon \mathbb{F} \twoheadrightarrow \Gamma$. 

Let $(E_{1,m})$ and $(E_{2,k})$ be nested exhaustive sequences of finite subsets of $\ker(\pi_1)$ and $\ker(\pi_2)$ respectively, defining truncated approximations $(\Gamma_{1,m})$ and $(\Gamma_{2,k})$. Since $\pi_2 \circ \phi = \pi_1$, we have $\phi(\ker(\pi_1)) \subseteq \ker(\pi_2)$. Thus, for any fixed $m$, $\phi(E_{1,m})$ is a finite subset of $\ker(\pi_2)$. Since $(E_{2,k})$ is exhaustive, there exists an index $k$ such that $\phi(E_{1,m}) \subseteq E_{2,k}$. This implies $\phi(\langle\langle E_{1,m} \rangle\rangle) \subseteq \langle\langle E_{2,k} \rangle\rangle$, allowing $\phi$ to descend to a group homomorphism on the quotients, which we will define as $\bar{\phi} \colon \Gamma_{1,m} \to \Gamma_{2,k}$. Just as before, $\bar{\phi}$ induces a continuous push-forward $\bar{\varphi} \colon \prme(\Gamma_{2,k}) \to \prme(\Gamma_{1,m})$ that maps finite-index probability measures to finite-index probability measures and thus $\bar{\varphi} (\prme_{\cogen}(\Gamma_{2,k})) \subseteq \prme_{\cogen}(\Gamma_{1,m})$. 

Let $\mu \in \prme_{\cogen}^{\local}(\Gamma)$ with respect to $\mathbb{F}_2$. By definition, its embedding in $\prme(\mathbb{F}_2)$ belongs to $\prme_{\cogen}(\Gamma_{2,k})$ for any $k$. Applying $\bar{\varphi}$, its embedding in $\prme(\mathbb{F}_1)$ must therefore belong to $\prme_{\cogen}(\Gamma_{1,m})$. Since such a $k$ can be chosen for every $m$, the embedding of $\mu$ is in $\prme_{\cogen}(\Gamma_{1,m})$ for all $m$. Hence $\mu$ is in $\prme_{\cogen}^{\local}(\Gamma)$ with respect to $\mathbb{F}_1$. By symmetry, we have shown independence for $\prme_{\cogen}^{\local}(\Gamma)$. Since the conjugation action is preserved by homomorphisms onto their image, the same proof holds for $\IRS_{\cogen}^{\local}(\Gamma)$. 
\end{proof}

In \cite{BeckerLubotzkyThom:2019} it was shown that, when $\Gamma$ is amenable, every IRS of $\Gamma$ is cosofic in $\mathbb{F}$, that is:

\begin{propn}[{\cite[Proposition 6.6]{BeckerLubotzkyThom:2019}}] \label{Am_all_co}
Let $\Gamma$ be an amenable group. Then $\IRS(\Gamma) = \IRS_{\coF}(\Gamma)$.
\end{propn}

This Proposition will allow us to restate Theorem \ref{BLT_main} in terms of $\coso$-stability.

\Needspace{7\baselineskip}
\begin{thm} \label{BLT_I_ver}
Let $\Gamma$ be a finitely generated group.
\begin{itemize}
\item[\textup{(i)}] If $\Gamma$ is $\Perm$-stable, then $\Gamma$ is $\coso$-stable.
\item[\textup{(ii)}] Suppose $\Gamma$ is amenable. Then $\Gamma$ is $\Perm$-stable if and only if $\Gamma$ is $\coso$-stable.   
\end{itemize}
\end{thm}
\begin{proof}
If $\Gamma$ is $\Perm$-stable, then $\IRS_{\coF}(\Gamma) = \IRS_{\cogen}(\Gamma)$ by Theorem \ref{BLT_main}. Thus, $\Gamma$ is $\coso$-stable. This also proves the forward implication in \textup{(ii)}. Conversely, suppose $\Gamma$ is amenable and $\coso$-stable. By Proposition \ref{Am_all_co} and $\coso$-stability, $\IRS(\Gamma) = \IRS_{\coF}(\Gamma) = \IRS_{\cogen}(\Gamma)$. Therefore, $\Gamma$ is $\Perm$-stable by Theorem \ref{BLT_main}.         
\end{proof}

\subsection{Faces} \label{faces_section}

In the Introduction, we defined the notion of a face of a convex subset $K$ of $\prme(\mathbb{F})$. More generally, let $K$ be a convex subset of a real vector space. Recall that a face $F$ of $K$ is a convex subset of $K$ such that, for all $p,q \in K$ and $t \in (0,1)$, if $tp+(1-t)q \in F$, then $p,q \in F$. For $S \subseteq K$, let $F_K(S)$ denote the smallest face of $K$ containing $S$, following \cite{Weis_2025}.  

\begin{lem} \label{face}
For every convex subset $S \subseteq K$, 
\begin{equation*}
F_K(S) = \{ x \in K \mid \text{there exist } y \in K \text{ and } t \in (0, 1] \text{ such that } tx + (1 - t)y \in S \}\text{.}
\end{equation*}
\end{lem}
\begin{proof}
For $p \in K$, write $F_K(p)=F_K(\{p\})$. Since $S$ is convex,
\cite[Corollary 7.3]{Weis_2025} gives
\begin{equation*}
F_K(S)=\bigcup_{p\in S} F_K(p)\text{.}
\end{equation*}
Let $x\in F_K(S)$. Choose $p\in S$ such that $x\in F_K(p)$.
By \cite[Proposition 4.1]{Weis_2025}, there exists $\varepsilon>0$ such that $p+\varepsilon(p-x)\in K$. Setting $y= p+\varepsilon(p-x)$ and $t=\varepsilon/(1+\varepsilon)\in(0,1)$, we obtain $tx+(1-t)y=p\in S$. Thus $x$ belongs to the set on the right-hand side.

Conversely, suppose $x,y\in K$ and $t\in(0,1]$ satisfy $tx+(1-t)y\in S$. If $t=1$, then $x\in S\subseteq F_K(S)$. If $t\in(0,1)$, then
$tx+(1-t)y\in F_K(S)$, and the face property implies $x\in F_K(S)$. This proves the equality.
\end{proof}

The preceding definitions and Lemma \ref{face} immediately give the following Corollaries.

\begin{coroll} \label{lin_face}
The set $\IRS_{\lin}(\Gamma)$ (resp. $\IRS_{\lin}^{\local}(\Gamma)$) is the smallest face of $\IRS_{\coF}(\Gamma)$ containing $\IRS_{\cogen}(\Gamma)$ (resp. $\IRS_{\cogen}^{\local}(\Gamma)$). 
\end{coroll}
\begin{proof}
By definition, $\IRS_{\lin}(\Gamma)= \{ \mu \in \IRS_{\coF}(\Gamma) \mid \text{there exist } \lambda \in \IRS_{\coF}(\Gamma) \text{ and } t \in (0, 1] \text{ such that } t \mu + (1 - t) \lambda \in \IRS_{\cogen}(\Gamma) \}$ and $\IRS_{\lin}^{\local}(\Gamma)= \{ \mu \in \IRS_{\coF}(\Gamma) \mid \text{there exist } \lambda \in \IRS_{\coF}(\Gamma) \text{ and } t \in (0, 1] \text{ such that } t \mu + (1 - t) \lambda \in \IRS_{\cogen}^{\local}(\Gamma) \}$. These identities and Lemma \ref{face} give the desired result.
\end{proof}

\begin{coroll} \label{I_face}
The group $\Gamma$ is $\coso_{\lin}$-stable (resp. $\coso_{\lin}^{\local}$-stable) if and only if $\IRS_{\cogen}(\Gamma)$ (resp. $\IRS_{\cogen}^{\local}(\Gamma)$) is not contained in any proper face of $\IRS_{\coF}(\Gamma)$. 
\end{coroll}
\begin{proof}
By definition, $\Gamma$ is $\coso_{\lin}$-stable (resp. $\coso_{\lin}^{\local}$-stable) if and only if $\IRS_{\coF}(\Gamma) = \IRS_{\lin}(\Gamma)$ (resp. $\IRS_{\coF}(\Gamma) = \IRS_{\lin}^{\local}(\Gamma)$). By Corollary \ref{lin_face}, these equalities hold if and only if $\IRS_{\cogen}(\Gamma)$ (resp. $\IRS_{\cogen}^{\local}(\Gamma)$) is not contained in any proper face of $\IRS_{\coF}(\Gamma)$.
\end{proof}

\subsection{Sofic, LEF, and residually finite groups}

Let $(X_n)$ be a sequence of finite sets. A sequence of functions $(\phi_n \colon \Gamma \to \Sym(X_n))$ is \emph{separating} if, for all $g \in \Gamma \smallsetminus \{ 1_{\Gamma }\}$, 
\begin{equation*}
d_{X_n}(\phi_n(g), \mathrm{id}_{X_n}) \to 1 \quad \text{as }n \to \infty\text{.}
\end{equation*} 

\begin{defn} \label{rf,lef,sof}
Let $\Gamma$ be a finitely generated group.
\begin{itemize}
\item[\textup{(i)}] The group $\Gamma$ is \emph{residually finite} if there exists a separating sequence of homomorphisms of $\Gamma$.
\item[\textup{(ii)}] The group $\Gamma$ is \emph{locally embeddable into finite groups} (LEF) if there exists a separating partial-homomorphism of $\Gamma$.
\item[\textup{(iii)}] The group $\Gamma$ is \emph{sofic} if there exists a separating almost-homomorphism of $\Gamma$.
\end{itemize}
\end{defn}

See, for example, \cite[Proposition 2.2]{bradford2024local} for the equivalence between our definition of LEF and the standard one. The equivalence between our definition of residual finiteness and the standard definition follows from the same argument.

\begin{defn}
Let $X$ be a (nonempty) finite $\Gamma$-set. Let $\mu$ be the finitely supported finite-index IRS of $\Gamma$ defined by
\begin{equation*}
\mu(A) = \Pr_{x\in X}\left( \Stab(x) \in A\right) \quad \text{for every Borel set } A \subseteq \Sub(\Gamma)\text{.}
\end{equation*}
We call $\mu$ the \emph{associated IRS} of $X$.
\end{defn}

Let $\delta_{1_\Gamma}$ denote the Dirac measure concentrated on the trivial subgroup $\{1_\Gamma\}$. Since this subgroup is normal, $\delta_{1_\Gamma}$ is an element of $\IRS(\Gamma)$. Part \textup{(iii)} in the following Proposition explains the origin of the term cosofic.  

\begin{propn} \label{r-l-c}
Let $\Gamma$ be a finitely generated group.
\begin{itemize}
\item[\textup{(i)}] The group $\Gamma$ is residually finite if and only if $\delta_{1_\Gamma} \in \prme_{\cogen}(\Gamma)$.

\item[\textup{(ii)}] The group $\Gamma$ is LEF if and only if $\delta_{1_\Gamma} \in \prme_{\cogen}^{\local}(\Gamma)$.

\item[\textup{(iii)}] The group $\Gamma$ is sofic if and only if $\delta_{1_\Gamma} \in \IRS_{\coF}(\Gamma)$.
\end{itemize}
\end{propn}
\begin{proof}
Part \textup{(iii)} is standard; see \cite[Proposition 6.1]{Gelander2018}. The proof of \textup{(i)} is also standard and is a simpler version of the following proof of \textup{(ii)}. 

Recall our presentation $\pi \colon \mathbb{F} \twoheadrightarrow \Gamma$. Let $K = \ker(\pi)$ and $K_{(n)} = K \cap B_{\mathbb{F}}(n)$ with $K_n= \langle \langle K_{(n)} \rangle \rangle$ and $\Gamma_n = \mathbb{F}/K_n$. The sequence $(\Gamma_n)$ defines a truncated approximation of $\Gamma$. Recall the embeddings $\prme(\Gamma) \subseteq \prme(\Gamma_n) \subseteq \prme(\mathbb{F})$. Therefore $\delta_{1_\Gamma} = \delta_K$. 

Let us prove the forward direction. Suppose $\Gamma$ is LEF, so there exists a separating partial-homomorphism $(\psi_m \colon \Gamma \to \Sym(Y_m))$. For each $m \in \mathbb{N}$, define $\Phi_m \colon \mathbb{F} \to \Sym(Y_m)$ by mapping each generator $s \in S$ to the permutation $\psi_m(\pi(s))$, and extending multiplicatively to all of $\mathbb{F}$. For $w \in \ker(\pi)$, since $(\psi_m)$ is a partial-homomorphism, there exists $M_w \in \mathbb{N}$ such that, for all $m \ge M_w$ we have $\Phi_m(w) = \mathrm{id}_{Y_m}$. Since $K_{(n)}$ is a finite set, we can define $M(n) = \max_{w \in K_{(n)}} M_w$. For all $m \ge M(n)$ every word in $K_{(n)}$ is mapped to the identity, hence $K_n \le \ker(\Phi_m)$. Let $\mu_{Y_m}$ be the associated IRS of the $\mathbb{F}$-set $Y_m$ defined by $\Phi_m \colon \mathbb{F} \to \Sym(Y_m)$. Then for $m \ge M(n)$ we have $\mu_{Y_m} \in \IRS_{\findex}(\Gamma_n)$.  

Consider a word $w \in \mathbb{F} \smallsetminus K$. Since $(\psi_m)$ is separating and $\Phi_m(w) = \psi_m(\pi(w))$ for large $m$, we have $d_{Y_m}(\Phi_m(w), \mathrm{id}_{Y_m}) \to 1$ as $m \to \infty$. Since $ B_{\mathbb{F}}(n) \smallsetminus K$ is finite there exists $m_n \ge M(n)$ such that, for every $w \in B_{\mathbb{F}}(n) \smallsetminus K$ the proportion of fixed points under $\Phi_{m_n}(w)$ is strictly less than $1/n$. Define $\mu_n = \mu_{Y_{m_n}}$. By Lemma \ref{local_alt}\textup{(ii)}, it remains to prove that $(\mu_n)$ converges to $\delta_K$. 

Showing $(\mu_n)$ converges to $\delta_K$ is equivalent to verifying $\mu_n(C_{r,W}) \to \delta_K(C_{r,W})$ for all cylinder sets $C_{r,W} \in \mathcal{Z}(\mathbb{F})$. For the first case, suppose $W \cap B_{\mathbb{F}}(r) = K_{(r)}$ and so $\delta_K(C_{r,W}) = 1$. 
\begin{equation*}
\mu_n(C_{r,W}) = \frac{1}{|Y_{m_n}|} \big|\{y \in Y_{m_n} \mid \mathrm{Stab}_{\Phi_{m_n}}(y) \cap B_{\mathbb{F}}(r) = K_{(r)} \}\big|
\end{equation*}
For $y$ to be an element of $\{y \in Y_{m_n} \mid \mathrm{Stab}_{\Phi_{m_n}}(y) \cap B_{\mathbb{F}}(r) = K_{(r)} \}$ we must have $\Phi_{m_n}(w)y = y$ for all $w \in K_{(r)}$ and $\Phi_{m_n}(w)y \neq y$ for all $w \in B_{\mathbb{F}}(r) \smallsetminus K_{(r)}$. For any $n \ge r$ we have $K_{(r)} \subseteq K_{(n)}$, hence $\Phi_{m_n}(w) = \mathrm{id}_{Y_{m_n}}$ for all $w \in K_{(r)}$ and so $\Phi_{m_n}(w)y = y$ for all $y \in Y_{m_n}$.
Hence, for all $n \ge r$,
\begin{equation*}
1 - \mu_n(C_{r,W}) \le \sum_{w \in B_{\mathbb{F}}(r) \smallsetminus K_{(r)}} \frac{|\mathrm{Fix}(\Phi_{m_n}(w))|}{|Y_{m_n}|}\text{.}
\end{equation*}
Each term in this finite sum is bounded by $1/n$. Since $r$ is fixed, $\mu_n(C_{r,W}) \to 1$ as $n \to \infty$.

The remaining case is when $W \cap B_{\mathbb{F}}(r) \neq K_{(r)}$ and so $\delta_K(C_{r,W}) = 0$. The cylinder sets $C_{r,W}$ and $C_{r,K}$ are disjoint, and   
\begin{equation*}
\mu_n(C_{r,K}) + \mu_n(C_{r,W}) \le 1 \text{.}
\end{equation*}
Since we proved $\mu_n(C_{r,K}) \to 1$ we immediately obtain $\mu_n(C_{r,W}) \to 0$. Together, the two cases show that $\mu_n \to \delta_K$. Therefore, Lemma \ref{local_alt}\textup{(ii)} gives $\delta_K \in \IRS_{\cogen}^{\local}(\Gamma) \subseteq \prme_{\cogen}^{\local}(\Gamma)$.

Let us now prove the backward direction. Suppose $\delta_{1_\Gamma} \in \prme_{\cogen}^{\local}(\Gamma)$. By Lemma \ref{local_alt}\textup{(i)}, there exists a sequence $(\mu_n)$ in $\prme(\mathbb{F})$ converging to $\delta_K$, with $\mu_n \in \prme_{\findex}(\Gamma_n)$ for every $n \in \mathbb{N}$. Consider the cylinder set $C_k = C_{k, K_{(k)}}$ for a fixed $k \in \mathbb{N}$. Since $\delta_K(C_k) = 1$ there exists $n_k \ge k$ such that $\mu_{n_k}(C_k) > 0$. Therefore there exists a finite-index subgroup $H_k$ of $\mathbb{F}$ that is in the support of $\mu_{n_k}$ and belongs to $C_k$. This means $H_k \cap B_{\mathbb{F}}(k) = K_{(k)}$ and $K_{n_k} \le H_k$.

Let $N_k$ be the normal core of $H_k$ in $\mathbb{F}$. Because $H_k$ has finite-index, $N_k$ is a
finite-index normal subgroup of $\mathbb{F}$. Since every normal subgroup in $\mathbb{F}$ contained in $H_k$ is also contained in its normal core, we deduce that $K_{n_k} \le N_k$.

Consider the finite set $X_k = \mathbb{F}/N_k$. Let $\Phi_k \colon \mathbb{F} \to \mathrm{Sym}(X_k)$ be the regular representation given by left-multiplication on the cosets $X_k$. Then $\ker(\Phi_k) = N_k$ and $\Phi_k(w) = \mathrm{id}_{X_k}$ for all $w \in K_{n_k}$. Define a set-theoretic section $c \colon \Gamma \to \mathbb{F}$ such that $\pi(c(g)) = g$ for all $g \in \Gamma$ and $c(1_\Gamma) = 1_{\mathbb{F}}$. Finally we define $\phi_k \colon \Gamma \to \mathrm{Sym}(X_k)$ by $\phi_k(g) = \Phi_k(c(g))$.

We will show $(\phi_k)$ is a separating partial-homomorphism. Let $g, h \in \Gamma$. Consider the word $w = c(gh)^{-1}c(g)c(h)$ in $\mathbb{F}$. Since $\pi(w) = (gh)^{-1}gh = 1_\Gamma$ it follows that $w \in K$. Let $L$ be the word length of $w$ in $\mathbb{F}$. Since $n_k \ge k$, for any $k \ge L$ we have $w \in K_{(n_k)} \subseteq K_{n_k}$. Thus, $\Phi_k(w) = \mathrm{id}_{X_k}$. Therefore $\Phi_k(c(gh))^{-1} \Phi_k(c(g)) \Phi_k(c(h)) = \mathrm{id}_{X_k}$ and hence $\phi_k(gh) = \phi_k(g)\phi_k(h)$. Since this equality holds for all $k \ge L$, the sequence $(\phi_k)$ is a partial-homomorphism.

Let $g \in \Gamma \smallsetminus \{1_\Gamma\}$. This means $c(g) \notin K$. Let $L$ be the word length of $c(g)$ in $\mathbb{F}$ so that for all $k \ge L$ we have $c(g) \in B_{\mathbb{F}}(k)$. Since $H_k \cap B_{\mathbb{F}}(k) = K_{(k)}$ and $c(g) \notin K$, for all $k \ge L$ it follows that $c(g) \notin H_k$. Since $N_k \le H_k$, we must have $c(g) \notin N_k$. Since $N_k$ is normal in $\mathbb{F}$, the permutation $\Phi_k(c(g))$ must have no fixed points. Otherwise, there exists a coset $vN_k \in X_k$ such that $c(g)vN_k = vN_k$ and so $c(g) \in vN_kv^{-1} = N_k$. Consequently, for all $k \ge L$,
\begin{equation*}
d_{X_k}(\phi_k(g), \mathrm{id}_{X_k}) = d_{X_k}(\Phi_k(c(g)), \mathrm{id}_{X_k}) = 1
\end{equation*}
showing $(\phi_k)$ is separating. Since $(\phi_k)$ is a separating partial-homomorphism, $\Gamma$ is LEF. 
\end{proof}

\begin{coroll} \label{sofic-LEF}
If $\Gamma$ is $\coso_{\vf}$-stable (resp. $\coso_{\vf}^{\local}$-stable) and sofic, then $\Gamma$ is residually finite (resp. LEF). 
\end{coroll}
\begin{proof}
Suppose that $\Gamma$ is sofic. Then $\delta_{1_\Gamma} \in \IRS_{\coF}(\Gamma)$ by Proposition \ref{r-l-c}\textup{(iii)}. Therefore, if $\Gamma$ is $\coso_{\vf}$-stable (resp. $\coso_{\vf}^{\local}$-stable), then $\delta_{1_\Gamma} \in \prme_{\cogen}(\Gamma)$ (resp. $\delta_{1_\Gamma} \in \prme_{\cogen}^{\local}(\Gamma)$). Hence, $\Gamma$ is residually finite (resp. LEF) by Proposition \ref{r-l-c}.   
\end{proof}

This gives another potential way to find new examples of non-sofic groups: a $\coso_{\vf}$-stable group that is not residually finite, or a $\coso_{\vf}^{\local}$-stable group that is not LEF, would be non-sofic.   

\subsection{Limiting IRS} \label{lim_irs_sec}

Let $(X_n)$ be a sequence of finite $\Gamma$-sets with associated IRSs $(\mu_{n})$. We will call $(X_n)$ \emph{convergent} if $(\mu_{n})$ converges to some measure $\mu$, which necessarily belongs to $\IRS_{\cogen}(\Gamma)$. We call $\mu$ the \emph{limiting IRS} of $(X_n)$. Let us state some properties of limiting IRSs, taken from \cite{BeckerLubotzkyThom:2019}, with the local analogues taken from \cite{bradford2024local}.  

\begin{lem}[{\cite[Lemma 7.5]{BeckerLubotzkyThom:2019}}] \label{stab_chal_lim}
Let $(X_n)$ be a convergent sequence of finite $\mathbb{F}$-sets with limiting IRS $\mu$. Then $(X_n)$ is a stability-challenge of $\Gamma$ if and only if $\mu \in \IRS_{\coF}(\Gamma)$.
\end{lem}

Let $N$ be a normal subgroup of $\mathbb{F}$. We will identify $\mathbb{F}/N$-actions with $\mathbb{F}$-actions whose kernels contain $N$. Recall that the kernel of an $\mathbb{F}$-action on $X$ is equal to 
\begin{equation*}
  \ker(\mathbb{F} \curvearrowright X) = \bigcap_{x \in X}\stab(x)\text{.}
\end{equation*}

\begin{lem} \label{fin_X}
Let $\mu$ be an IRS of $\Gamma$.
\begin{itemize}
\item[\textup{(i)}] Suppose $\mu \in \IRS_{\cogen}(\Gamma)$. Then there exists a sequence of finite $\Gamma$-sets whose associated IRSs converge to $\mu$.

\item[\textup{(ii)}] Suppose $\mu \in \IRS_{\cogen}^{\local}(\Gamma)$. Then for any truncated approximation $(\Gamma_n)$ of $\Gamma$ there exists a sequence of finite $\mathbb{F}$-sets whose associated IRSs $(\mu_n)$ in $\IRS(\mathbb{F})$ converge to $\mu$ and $\mu_n \in \IRS_{\findex}(\Gamma_n)$ for each $n \in \mathbb{N}$.     
\end{itemize}
\end{lem}
\begin{proof}
Part \textup{(i)} follows from \cite[Lemma 4.4]{BeckerLubotzkyThom:2019}. Suppose $\mu \in \IRS_{\cogen}^{\local}(\Gamma)$. Then, by Lemma \ref{local_alt}, for any truncated approximation $(\Gamma_n)$ of $\Gamma$ there exists a sequence $(\mu_n)$ in $\prme(\mathbb{F})$ converging to $\mu$ such that $\mu_n \in \IRS_{\findex}(\Gamma_n)$ for every $n \in \mathbb{N}$. By \cite[Lemma 4.5]{bradford2024local}, we have proved \textup{(ii)}.
\end{proof}

Note that if $(X_n)$ is the sequence of finite $\mathbb{F}$-sets in Lemma \ref{fin_X}\textup{(ii)}, then the $\mathbb{F}$-action on $X_n$ factors through $\Gamma_n$ for every $n \in \mathbb{N}$. Equivalently, for every truncated approximation $(\Gamma_n)$ of $\Gamma$, there is a sequence $(X_n)$ such that each $X_n$ is a finite $\Gamma_n$-set, whose associated IRSs converge to $\mu$.          

\begin{lem} \label{sequ_size}
Let $(X_n)$ be a convergent sequence of finite $\Gamma$-sets with limiting IRS $\mu$ and $\lvert X_n \rvert \to \infty$. Suppose $(m_k)$ is a sequence of positive integers such that $m_k \to \infty$. Then there exists a sequence $(Y_k)$ of finite $\Gamma$-sets with the following three properties:
\begin{itemize}
\item[\textup{(i)}] There exists a nondecreasing sequence $(n_k)$ with $n_k \to \infty$ such that $\ker(\Gamma \curvearrowright X_{n_k})=\ker(\Gamma \curvearrowright Y_k)$ for all sufficiently large $k$. 
\item[\textup{(ii)}] For every $k \in \mathbb{N}$, we have $\lvert Y_k \rvert = m_k$. 
\item[\textup{(iii)}] The limiting IRS of $(Y_k)$ is $\mu$.
\end{itemize}  
\end{lem}
\begin{proof}
The existence of a sequence $(Y_k)$ satisfying \textup{(ii)} and \textup{(iii)} follows from \cite[Lemma 7.6]{BeckerLubotzkyThom:2019}. In the construction in the proof of \cite[Lemma 7.6]{BeckerLubotzkyThom:2019}, there is an increasing sequence $(i_n)$ such that, whenever $i_n \leq k < i_{n+1}$, the $\Gamma$-set $Y_k$ is a disjoint union of copies of $X_n$ and a trivial $\Gamma$-set. Hence $\ker(\Gamma \curvearrowright Y_k)=\ker(\Gamma \curvearrowright X_n)$, which proves \textup{(i)}.          
\end{proof}

\begin{propn} \label{6.1-6.3}
Let $(X_n)$ be a convergent sequence of finite $\mathbb{F}$-sets with limiting IRS $\mu$. Suppose $(Y_n)$ is a sequence of finite $\mathbb{F}$-sets with $\lvert X_n \rvert = \lvert Y_n \rvert$ for all $n \in \mathbb{N}$ and $d_{\gen}(X_n, Y_n) \to 0$. Then $(Y_n)$ is convergent with limiting IRS $\mu$.    
\end{propn}
\begin{proof}
By \cite[Proposition 6.3]{BeckerLubotzkyThom:2019}, $d_{\gen}(X_n, Y_n) \to 0$ implies that $d_{\stat}(X_n, Y_n) \to 0$ (see \cite[Section 6]{BeckerLubotzkyThom:2019} for the definition of $d_{\stat}$). It follows from \cite[Lemma 6.1\textup{(i)}]{BeckerLubotzkyThom:2019} that $(Y_n)$ has the limiting IRS $\mu$. 
\end{proof}

\subsection{Permutation-stability and convergent stability-challenges}

Lemma \ref{the_rest} characterised permutation-stability in terms of stability-challenges. We will show that we can characterise permutation-stability using only convergent stability-challenges, where convergence is understood in the sense of Section \ref{lim_irs_sec}.

\begin{lem} \label{only_convergent}
Let $\Gamma$ be a finitely generated group, and $\intervalset$ an interval as in equation (\ref{intervalset_def}).
\begin{itemize}
\item[\textup{(i)}] The group $\Gamma$ is $\Perm_{\pintervalset}$-stable (resp. $\Perm_{\pintervalset}^{\local}$-stable) if and only if every convergent stability-challenge of $\Gamma$ admits an $\intervalset$-flexible-solution (resp. $\intervalset$-flexible-local-solution).
\item[\textup{(ii)}] The group $\Gamma$ is $\Perm_{\pflexible}$-stable (resp. $\Perm_{\pflexible}^{\local}$-stable) if and only if every convergent stability-challenge of $\Gamma$ admits a flexible-solution (resp. flexible-local-solution).
\item[\textup{(iii)}] The group $\Gamma$ is $\Perm$-stable (resp. $\Perm^{\local}$-stable) if and only if every convergent stability-challenge of $\Gamma$ admits a solution (resp. local-solution).
\end{itemize}
\end{lem}
\begin{proof}
Suppose every convergent stability-challenge of $\Gamma$ has a very-flexible-solution, but there exists a stability-challenge $(X_n)$ of $\Gamma$ for which no very-flexible-solution exists. After passing to a subsequence, we can assume there exists $\epsilon>0$ such that for any sequence of finite $\Gamma$-sets $(Y_n)$ with $\lvert X_n \rvert \leq \lvert Y_n \rvert$ for all $n \in \mathbb{N}$, we must have $D(X_n, Y_n) > \epsilon$ for all $n \in \mathbb{N}$.  By compactness, $(X_n)$ must have a convergent subsequence. We have shown this subsequence cannot have a very-flexible-solution, giving a contradiction. Therefore every convergent stability-challenge of $\Gamma$ having a very-flexible-solution implies every stability-challenge of $\Gamma$ has a very-flexible-solution. Combining this with Theorem \ref{equivalent-ways} shows that $\Gamma$ is $\Perm_{\pvf}$-stable if and only if  every convergent stability-challenge of $\Gamma$ has a very-flexible-solution.

Now suppose every convergent stability-challenge of $\Gamma$ has an $\intervalset$-flexible-solution, but there exists a stability-challenge $(X_n)$ of $\Gamma$ for which no $\intervalset$-flexible-solution exists. We have already shown $(X_n)$ must have a very-flexible-solution. Hence for any very-flexible-solution $(Y_n)$ of $(X_n)$ we have     
\begin{equation*}
\limsup_{n \rightarrow \infty}\frac{\lvert X_n \rvert}{\lvert Y_n \rvert}\notin \intervalset\text{.}
\end{equation*}
After passing to subsequences, there exists a convergent stability-challenge that has no $\intervalset$-flexible-solution, giving a contradiction. Therefore every convergent stability-challenge of $\Gamma$ having an $\intervalset$-flexible-solution implies every stability-challenge of $\Gamma$ has an $\intervalset$-flexible-solution. Lemma \ref{the_rest} therefore proves the non-local case of \textup{(i)}.

If $\Gamma$ is $\Perm_{\pflexible}$-stable, then every stability-challenge of $\Gamma$ admits a flexible-solution by Lemma \ref{the_rest}. Suppose every convergent stability-challenge of $\Gamma$ admits a flexible-solution. Then by the non-local case of \textup{(i)} $\Gamma$ is $\Perm_{\mkern-4mu 1}$-stable, which is equivalent to being $\Perm_{\pflexible}$-stable by Lemma \ref{usual-flex-def}. This proves the non-local case of \textup{(ii)}.

Part \textup{(iii)} follows from \cite[Lemma 7.4]{BeckerLubotzkyThom:2019} in the non-local case and \cite[Proposition 4.7]{bradford2024local} in the local case. The local cases of \textup{(i)} and \textup{(ii)} are proved analogously to their respective non-local cases.
\end{proof}

\subsection{Partially-cosofic IRS} \label{partial_section}

A characterisation of $\Perm^{\local}$-stability for amenable groups was given by Bradford in \cite{bradford2024local} using partially-cosofic IRSs, which we now define.

\begin{defn}[{\cite[Definition 4.8]{bradford2024local}}] \label{partially-coso-def}
Let $\mu$ be an IRS of $\Gamma$. We say that $\mu$ is \emph{partially-cosofic} in $\Gamma$ if there exists a sequence $(N_n)$ of finite-index normal subgroups of $\mathbb{F}$ that converge to $\ker(\pi)$ in $\Sub(\mathbb{F})$ and there exists a sequence $(\mu_n)$ such that $\mu_n \in \IRS(\mathbb{F}/N_n)$ for every $n \in \mathbb{N}$ and $(\mu_n)$ converges to $\mu$ in $\IRS(\mathbb{F})$. We will define $\IRS_{\cogen}^{\partially}(\Gamma)$ to be the set of partially-cosofic IRS of $\Gamma$.
\end{defn}

Note that the groups $\mathbb{F}/N_n$ are finite and converge to $\Gamma$ in the space of marked groups associated to $\mathbb{F}$.

\begin{thm}[{\cite[Theorem 4.9]{bradford2024local}}] \label{brad-main}
Let $\Gamma$ be an amenable group. Then $\Gamma$ is $\Perm^{\local}$-stable if and only if $\IRS(\Gamma)= \IRS_{\cogen}^{\partially}(\Gamma)$.
\end{thm}

We now relate locally-cosofic IRSs to the partially-cosofic IRSs.

\begin{lem} \label{p=l}
Let $\Gamma$ be a finitely generated group.
\begin{itemize}
\item[\textup{(i)}] $\IRS_{\cogen}^{\partially}(\Gamma) \subseteq \IRS_{\cogen}^{\local}(\Gamma)$.
\item[\textup{(ii)}] If $\Gamma$ is LEF, then $\IRS_{\cogen}^{\partially}(\Gamma) =\IRS_{\cogen}^{\local}(\Gamma)$.
\end{itemize}
\end{lem}
\begin{proof}
Suppose $\mu \in \IRS_{\cogen}^{\partially}(\Gamma)$. Then $\mu \in \IRS(\Gamma)$ and there exists a sequence $(N_n)$ of finite-index normal subgroups of $\mathbb{F}$ that converge to $\ker(\pi)$ in $\Sub(\mathbb{F})$ and there exists a sequence $(\mu_n)$ such that $\mu_n \in \IRS(\mathbb{F}/N_n)$ for every $n \in \mathbb{N}$ and $(\mu_n)$ converges to $\mu$ in $\IRS(\mathbb{F})$. For any finite set $E \subseteq \ker(\pi)$ we have $\langle \langle E \rangle \rangle \subseteq N_n$ for all sufficiently large $n$. This means $\IRS(\mathbb{F}/N_n) \subseteq \IRS(\mathbb{F}/ \langle \langle E \rangle \rangle)$ for all sufficiently large $n$. Since $\mathbb{F}/N_n$ is finite, every IRS of $\mathbb{F}/N_n$ is a finite-index IRS of $\mathbb{F}/N_n$. Hence $\IRS(\mathbb{F}/N_n) \subseteq \IRS_{\findex}(\mathbb{F}/ \langle \langle E \rangle \rangle)$ for all sufficiently large $n$. Therefore $\mu_n \in \IRS_{\findex}(\mathbb{F}/ \langle \langle E \rangle \rangle)$ for all sufficiently large $n$. This means $\mu \in \IRS_{\cogen}(\mathbb{F}/ \langle \langle E \rangle \rangle)$ for any finite set $E \subseteq \ker(\pi)$. Therefore $\mu \in \IRS_{\cogen}^{\local}(\Gamma)$ and we have $\IRS_{\cogen}^{\partially}(\Gamma) \subseteq  \IRS_{\cogen}^{\local}(\Gamma)$.

Suppose $\Gamma$ is LEF and let $\mu \in \IRS_{\cogen}^{\local}(\Gamma)$. We adapt the second half of the proof of \cite[Theorem 4.9]{bradford2024local} to show $\mu \in \IRS_{\cogen}^{\partially}(\Gamma)$. Let $(r_n)$ be a strictly increasing sequence of positive integers. Define $E_n = \ker(\pi) \cap B_{\mathbb{F}}(r_n)$ and $\Gamma_n = \mathbb{F}/ \langle \langle E_n \rangle \rangle$. Since $(\Gamma_n)$ is a truncated approximation of $\Gamma$, Lemma \ref{fin_X}\textup{(ii)} gives a sequence of finite $\mathbb{F}$-sets whose associated IRSs $(\mu'_n)$ converge to $\mu$ and $\mu'_n \in \IRS_{\findex}(\Gamma_n)$ for each $n \in \mathbb{N}$. Since $\Gamma$ is LEF, then (by the characterisation of LEF in the space of marked groups \cite[Lemma 3.1]{bradford2024local}) there exists a sequence $(N_n)$ of finite-index normal subgroups of $\mathbb{F}$ that converge to $\ker(\pi)$ in $\Sub(\mathbb{F})$. Define $\Lambda_n = \mathbb{F}/N_n$. After passing to subsequences, we may assume $E_n \subseteq N_n$ and $N_n \cap B_{\mathbb{F}}(n) = \langle \langle E_n \rangle \rangle \cap B_{\mathbb{F}}(n) = \ker(\pi) \cap B_{\mathbb{F}}(n)$ for all $n \in \mathbb{N}$. Applying the construction following equation (5) in the proof of \cite[Theorem 4.9]{bradford2024local}, we obtain finite marked groups $(\Delta_n)$ converging to $\Gamma$ and measures $\nu_n \in \IRS(\Delta_n)$ converging to $\mu$. Hence $\mu \in \IRS_{\cogen}^{\partially}(\Gamma)$.
\end{proof}

\begin{lem} \label{local-to-IRS}
Let $(X_n)$ be a local $\Gamma$-set with associated IRSs $(\mu_n)$. Then there exists a truncated approximation $(\Gamma_n)$ of $\Gamma$ such that $\mu_n \in \IRS_{\findex}(\Gamma_n)$ for each $n \in \mathbb{N}$.
\end{lem}
\begin{proof}
Since $(X_n)$ is a local $\Gamma$-set, there exists a nested exhaustive sequence $(E_n)$ of finite subsets of $\ker(\pi)$ such that $E_n \subseteq \ker(\mathbb{F} \curvearrowright X_n)$ for each $n \in \mathbb{N}$. Define $\Gamma_n = \mathbb{F}/ \langle \langle E_n \rangle \rangle$. Then $(\Gamma_n)$ is a truncated approximation of $\Gamma$ such that $\mu_n \in \IRS_{\findex}(\Gamma_n)$ for each $n \in \mathbb{N}$.  
\end{proof}

\Needspace{7\baselineskip}
\begin{thm} \label{BLT_I_ver_local}
Let $\Gamma$ be a finitely generated group.
\begin{itemize}
\item[\textup{(i)}] If $\Gamma$ is $\Perm^{\local}$-stable, then $\Gamma$ is $\coso^{\local}$-stable.
\item[\textup{(ii)}] Suppose $\Gamma$ is amenable. Then $\Gamma$ is $\Perm^{\local}$-stable if and only if $\Gamma$ is $\coso^{\local}$-stable.   
\end{itemize}
\end{thm}
\begin{proof}
Suppose $\Gamma$ is $\Perm^{\local}$-stable. Let $\mu \in \IRS_{\coF}(\Gamma)$. Then $\mu \in \IRS_{\cogen}(\mathbb{F})$ and so, by Lemma \ref{fin_X}\textup{(i)}, there exists a convergent sequence $(X_n)$ of finite $\mathbb{F}$-sets with limiting IRS $\mu$. By Lemma \ref{stab_chal_lim}, $(X_n)$ is a stability-challenge of $\Gamma$. By Lemma \ref{the_rest}, there exists a local-solution $(Y_n)$ to $(X_n)$. By Proposition \ref{6.1-6.3}, $(Y_n)$ has associated IRSs $(\mu_n)$ that converge to $\mu$. Since $(Y_n)$ is a local $\Gamma$-set, Lemma \ref{local-to-IRS} gives a truncated approximation $(\Gamma_n)$ of $\Gamma$ such that $\mu_n \in \IRS_{\findex}(\Gamma_n)$ for each $n \in \mathbb{N}$. By Lemma \ref{local_alt}\textup{(ii)}, $\mu \in \IRS_{\cogen}^{\local}(\Gamma)$. Hence $ \IRS_{\coF}(\Gamma) = \IRS_{\cogen}^{\local}(\Gamma)$ which is the definition of $\Gamma$ being $\coso^{\local}$-stable.  

Now suppose $\Gamma$ is amenable and $\coso^{\local}$-stable. Since amenable groups are sofic, we have $\delta_{1_\Gamma} \in \IRS_{\coF}(\Gamma)$ by Proposition \ref{r-l-c}. Since $\Gamma$ is $\coso^{\local}$-stable, we have $\delta_{1_\Gamma} \in \IRS_{\cogen}^{\local}(\Gamma)$. Since $\IRS_{\cogen}^{\local}(\Gamma) \subseteq \prme_{\cogen}^{\local}(\Gamma)$, Proposition \ref{r-l-c} therefore gives that $\Gamma$ is LEF. Since $\Gamma$ is LEF,  Lemma \ref{p=l}\textup{(ii)} gives $\IRS_{\cogen}^{\partially}(\Gamma) =\IRS_{\cogen}^{\local}(\Gamma)$. Moreover, since $\Gamma$ is amenable, Proposition \ref{Am_all_co} and $\coso^{\local}$-stability show $\IRS(\Gamma) = \IRS_{\coF}(\Gamma) = \IRS_{\cogen}^{\local}(\Gamma)$. Therefore $\IRS_{\cogen}^{\partially}(\Gamma) = \IRS(\Gamma)$  and $\Gamma$ is $\Perm^{\local}$-stable by Theorem \ref{brad-main}.    
\end{proof}

\section{Very-flexible-stability} \label{vfs_section}

We will show that $\Perm_{\pvf}$-stability (resp. $\Perm_{\pvf}^{\local}$-stability) implies $\coso_{\vf}$-stability (resp. $\coso_{\vf}^{\local}$-stability) (Theorem \ref{VFS_forward}), thus proving part \textup{(i)} of Theorem \ref{main} and its local analogue.

For any $\mathbb{F}$-set $Y$, any $y \in Y$, and any integer $r \ge 0$, let $B_Y(y,r) = B_{\mathbb{F}}(r)\cdot y$ denote the set of vertices whose distance from $y$ is at most $r$ in the Schreier graph of $\mathbb{F} \curvearrowright Y$ with respect to the set of generators $S$. Now let $Y$ be a nonempty finite $\mathbb{F}$-set. Recall that $\pow(Y)$ denotes the power set of $Y$, and let $\stab_Y \colon Y \to \Sub (\mathbb{F})$ be the stabiliser function associated to the $\mathbb{F}$-action on $Y$. We define the function $\Phi_Y \colon \pow(Y) \smallsetminus\{ \varnothing \} \to \prme(\mathbb{F})$ by
\begin{equation*}
\Phi_Y(Z)(A) = \Pr_{z\in Z}\left( \Stab_Y(z) \in A\right) \quad \text{for every nonempty } Z \subseteq Y \text{ and Borel set } A \subseteq \Sub(\mathbb{F})\text{.} 
\end{equation*}
That is, $\Phi_Y(Z)$ is the distribution of $\Stab_Y(z)$ when $z$ is chosen uniformly from $Z$. Note that $\Phi_Y(Y)$ is the IRS associated to $Y$. If $\Phi_Y(Y) \in \IRS_{\findex}(\Gamma)$, then $\Phi_Y(Z) \in \prme_{\findex}(\Gamma)$ for all nonempty $Z \subseteq Y$. The following Proposition mirrors \cite[Proposition 6.3]{BeckerLubotzkyThom:2019}.

\begin{propn} \label{conv}
Let $(X_n)$ be a convergent sequence of finite $\mathbb{F}$-sets with limiting IRS $\mu$. Suppose $(Y_n)$ is a sequence of finite $\mathbb{F}$-sets such that the flexible distance $D(X_n, Y_n) \to 0$. Then there exists a sequence of subsets $Z_n \subseteq Y_n$ such that $\lvert X_n \rvert = \lvert Z_n \rvert$ for all $n \in \mathbb{N}$ and $\Phi_{Y_n}(Z_n) \to \mu$ as $n \to \infty$.  
\end{propn}

\begin{proof}
Since $D(X_n, Y_n) \to 0$, there exists a sequence $(i_n)$, with $i_n \in \inj(X_n, Y_n)$, such that  $\lVert i_n \rVert_{\flex} \to 0$. Set $Z_n = i_n(X_n)$. For each $n \in \mathbb{N}$ define $P_n$ to be the set of points in $X_n$ at which $i_n$ fails to be $S$-equivariant.
\begin{equation*}
P_n = \bigcup_{s \in S} \{x \in X_n \mid i_n(s \cdot x) \ne s \cdot i_n(x)\}\text{.}
\end{equation*}
Fix an integer $r >0$. Let $Q_n^r$ be the set of points in $X_n$ that are a distance greater than $r$ from $P_n$.
\begin{equation*}
Q_n^r = X_n \smallsetminus B_{X_n}(P_n, r)\text{,} \qquad \text{where } B_{X_n}(P_n, r) = \bigcup_{x \in P_n}B_{X_n}(x, r)\text{.}
\end{equation*}
The relative size of $B_{X_n}(P_n, r)$ in $X_n$ tends to zero:
\begin{equation*}
\frac{|B_{X_n}(P_n, r)|}{|X_n|} \le (2|S|)^{r+1} \frac{|P_n|}{|X_n|} \leq \underbrace{(2|S|)^{r+1}\left( |S| \lVert i_n \rVert_{\flex} \right)}_{\to 0 \text{ as } n \to \infty}
\end{equation*}
and therefore 
\begin{equation*}
\frac{|Q_n^r|}{|X_n|} \to 1 \quad \text{as } n \to \infty\text{.}
\end{equation*}
For all $x \in Q_n^r$ and $w \in B_\mathbb{F}(r)$, induction on the word length of $w$ gives $i_n(w \cdot x) = w \cdot i_n(x)$. Therefore, 
\begin{equation*}
\stab_{X_n}(x) \cap B_\mathbb{F}(r) = \stab_{Y_n}(i_n(x)) \cap B_\mathbb{F}(r)\text{.}
\end{equation*}
Let $\mu_n = \Phi_{X_n}(X_n)$ and $\nu_n = \Phi_{Y_n}(Z_n)$. The measures $\mu_n$ and $\nu_n$ are the distributions of the stabilisers of uniformly chosen points of $X_n$ and $Z_n$ respectively. Hence, for all cylinder sets $C_{r,W} \in \mathcal{Z}(\mathbb{F})$,
\begin{equation*}
\left|\mu_n(C_{r,W}) - \nu_n(C_{r,W})\right| \le \underbrace{1 - \frac{|Q_n^r|}{|X_n|}}_{\to 0 \text{ as } n \to \infty}
\end{equation*}
By assumption, $\mu_n \to \mu$. Therefore $\nu_n \to \mu$.
\end{proof}

\begin{propn} \label{suppp}
Let $(X_n)$ be a convergent sequence of finite $\mathbb{F}$-sets with limiting IRS $\mu$. Suppose there exists a sequence $(Y_n)$ of finite $\Gamma$-sets (resp. local $\Gamma$-set) such that the flexible distance $D(X_n, Y_n) \to 0$. Then $\mu \in \prme_{\cogen}(\Gamma)$ (resp. $\mu \in \prme_{\cogen}^{\local}(\Gamma)$). 
\end{propn}
\begin{proof}
Suppose first that each $Y_n$ is a finite $\Gamma$-set. Then, the associated IRS of $Y_n$ is an element of $\IRS_{\findex}(\Gamma)$ for all $n \in \mathbb{N}$. Hence, for any nonempty subset $Z_n \subseteq Y_n$ we have $\Phi_{Y_n}(Z_n) \in \prme_{\findex}(\Gamma)$. Proposition \ref{conv} provides subsets $Z_n \subseteq Y_n$ such that $\Phi_{Y_n}(Z_n) \to \mu$. Therefore $\mu \in \prme_{\cogen}(\Gamma)$.

Now suppose $(Y_n)$ is a local $\Gamma$-set. By Lemma \ref{local-to-IRS}, there exists a truncated approximation $(\Gamma_n)$ of $\Gamma$ such that $\Phi_{Y_n}(Y_n) \in \IRS_{\findex}(\Gamma_n)$ for all $n \in \mathbb{N}$. Hence, for any nonempty subset $Z_n \subseteq Y_n$ we have $\Phi_{Y_n}(Z_n) \in \prme_{\findex}(\Gamma_n)$. By Proposition \ref{conv}, there exists such a sequence $\Phi_{Y_n}(Z_n)$ converging to $\mu$. For every fixed $M$, we have $\Phi_{Y_n}(Z_n) \in \prme(\Gamma_M)$ whenever $n \geq M$. Since $\prme(\Gamma_M)$ is closed, it follows that $\mu \in \prme(\Gamma_M)$ for every $M$, and hence $\mu \in \prme(\Gamma)$. Therefore, Lemma \ref{local_alt}\textup{(ii)} gives $\mu \in \prme_{\cogen}^{\local}(\Gamma)$.  
\end{proof}

\begin{thm} \label{VFS_forward}
If $\Gamma$ is $\Perm_{\pvf}$-stable (resp. $\Perm_{\pvf}^{\local}$-stable), then $\Gamma$ is $\coso_{\vf}$-stable (resp. $\coso_{\vf}^{\local}$-stable).
\end{thm}
\begin{proof}
Let $\mu \in \IRS_{\coF}(\Gamma)$. Then $\mu \in \IRS_{\cogen}(\mathbb{F})$ and so, by Lemma \ref{fin_X}\textup{(i)}, there exists a convergent sequence $(X_n)$ of finite $\mathbb{F}$-sets with limiting IRS $\mu$. By Lemma \ref{stab_chal_lim},  the sequence $(X_n)$ is a stability-challenge of $\Gamma$. 

Suppose $\Gamma$ is $\Perm_{\pvf}$-stable (resp. $\Perm_{\pvf}^{\local}$-stable). Then, by  Theorem \ref{equivalent-ways}, there exists a very-flexible-solution (resp. very-flexible-local-solution) to $(X_n)$. Proposition \ref{suppp} therefore gives $\mu \in \prme_{\cogen}(\Gamma)$ (resp. $\mu \in \prme_{\cogen}^{\local}(\Gamma)$). Since $\mu$ was arbitrary, $\Gamma$ is $\coso_{\vf}$-stable (resp. $\coso_{\vf}^{\local}$-stable).        
\end{proof}

\subsection{Very-flexible-stability for amenable groups}

We will show that, for amenable groups $\Perm_{\pvf}$-stability (resp. $\Perm_{\pvf}^{\local}$-stability) is equivalent to $\coso_{\vf}$-stability (resp. $\coso_{\vf}^{\local}$-stability) (Theorem \ref{am_supp}), thus allowing us to prove Theorem \ref{main} and its local analogue. The main technical result needed for this equivalence is Proposition \ref{rev}. We will change perspective from actions to Schreier graphs.

For a directed graph $\mathcal{G}$ with vertex set $V$ and edges labelled by $S$, write $E \subseteq V \times S \times V$ for its edge set, where $(a,s,b) \in E$ represents an edge from $a$ to $b$ labelled $s$. For a subset of vertices $W \subseteq V$, let $\mathcal{G}[W]$ denote the subgraph of $\mathcal{G}$ which has vertex set $W$ and edge set $E[W]$ consisting of all elements in $E$ that are edges connecting elements in $W$. 

For an $\mathbb{F}$-set $X$, let $\sch(\mathbb{F},X,S)$ denote the corresponding Schreier graph of the action, where the vertex set is $X$ and the edge set $E_X \subseteq X \times S \times X$ is defined as $E_X = \{ (x, s, s \cdot x) \mid x \in X, s \in S \}$. When it is clear, we will simply denote this Schreier graph by $\sch(X)$. 

Now suppose $X$ and $Y$ are nonempty finite $\mathbb{F}$-sets with $\lvert X \rvert \leq \lvert Y \rvert$. Define a function $\Delta_Y \colon Y \times S \times Y \to \{0, 1\}$ by 
\begin{equation*}
\Delta_Y(e) = \begin{cases} 0 & \text{if } e \in E_Y \\ 1 & \text{if } e \notin E_Y\text{.} \end{cases}
\end{equation*}
For $i \in \inj(X, Y)$, we can reinterpret $\|i\|_{\flex}$ in terms of how close $\sch(X)$ is to being embedded into $\sch(Y)$ by $i$:
\begin{equation*}
\|i\|_{\flex} = \frac{1}{\lvert S \rvert \lvert X \rvert} \sum_{s \in S} \sum_{x \in X} \Delta_Y \big( i(x), s, i(s \cdot x) \big)\text{.}
\end{equation*}

Recall that if $G \leq \mathbb{F}$, then $\mathbb{F}/G$ is an $\mathbb{F}$-set under left multiplication. If $\ker(\pi) \leq G$, this action factors through $\Gamma$, so $\mathbb{F}/G$ can be regarded as a $\Gamma$-set. We will need the following two basic properties of Schreier graphs, given in Lemmas \ref{stab_X} and \ref{sub_graph} (the first of which follows immediately from the labelled orbit-stabiliser Theorem).

\begin{lem} \label{stab_X}
Suppose $X$ is an $\mathbb{F}$-set. Then for any $x \in X$, the graph $\sch(\mathbb{F}/ \stab(x))$ is isomorphic to the connected component of $\sch(X)$ containing $x$. 
\end{lem}

\begin{lem} \label{sub_graph}
Let $G,H \leq \mathbb{F}$, and let $r \geq 0$ be an integer. Suppose $G \cap B_{\mathbb{F}}(2r+1) = H \cap B_{\mathbb{F}}(2r+1)$. Then
\begin{equation*}
\sch(\mathbb{F}/ G)[B_{\mathbb{F}/ G}(G,r)] \cong \sch(\mathbb{F}/ H)[B_{\mathbb{F}/ H}(H,r)]\text{.}
\end{equation*}
by a label-preserving isomorphism sending the basepoint $G$ to the basepoint $H$.
\end{lem}
\begin{proof}
Let $w_1,w_2 \in \mathbb{F}$ be words with word lengths $\lvert w_1 \rvert \le r+1$ and  $\lvert w_2 \rvert \leq r$. Then $w_1G=w_2G$ if and only if $w_1H=w_2H$. Therefore, the function $\phi \colon B_{\mathbb{F}/ G}(G,r) \to B_{\mathbb{F}/ H}(H,r)$ defined by $\phi(wG)=wH$ is a bijection between the vertex sets of the two induced subgraphs. Let $uG$ and $vG$ be vertices in $\sch(\mathbb{F}/ G)[B_{\mathbb{F}/ G}(G,r)]$ satisfying $\lvert u \rvert ,\lvert v \rvert \leq r$. An edge labelled $s \in S$ exists from  a vertex $uG$ to a vertex $vG$ if and only if $suG = vG$. Since $\lvert su \rvert \le r+1$ and $\lvert v \rvert \leq r$, it follows that $suH = vH$. Therefore, $\phi$ induces the necessary isomorphism. 
\end{proof}

\begin{defn}
A family $\mathcal{X}$ of finite nonempty graphs is called \emph{hyperfinite} if, for every $\epsilon > 0$, there exists an integer $r>0$ such that for every $\mathcal{G} \in \mathcal{X}$ with vertex set $V$, there exists a subset $W \subseteq V$ satisfying 
\begin{equation*}
\frac{\lvert W \rvert }{ \lvert V \rvert } < \epsilon
\end{equation*}
and such that removing all edges incident to $W$ leaves a graph in which every connected component has at most $r$ vertices.  
\end{defn}

\begin{propn} \label{x_hyp}
Let $\Gamma$ be amenable, and let $\mu \in \IRS(\Gamma)$. Suppose $(X_n)$ is a convergent sequence of finite $\mathbb{F}$-sets with limiting IRS $\mu$. Then the sequence of graphs $(\sch(X_n))$ is a hyperfinite family.      
\end{propn}
\begin{proof}
We follow the proof of \cite[Proposition 6.5]{BeckerLubotzkyThom:2019}, and use the same definitions of probability-measure-preserving actions and hyperfinite actions from \cite{BeckerLubotzkyThom:2019}. By \cite[Proposition 13]{agv}, there exists a probability-measure-preserving $\Gamma$-space $X$ whose associated IRS is $\mu$. Since $\Gamma$ is amenable, \cite{OW} implies the action of $\Gamma$ on $X$ is hyperfinite. Hence, by \cite[Theorem 1.1]{schramm2008}, the sequence $(\sch(X_n))$ is hyperfinite.
\end{proof}

For $\mu \in \prme(\mathbb{F})$ and an integer $r >0$, define an open neighbourhood of the support of $\mu$ by
\begin{equation*}
U_r^\mu = \bigcup_{H \in \supp(\mu)}C_{r, H} \text{.}
\end{equation*}

\begin{lem} \label{U_r}
Suppose a sequence $(\mu_n)$ in $\prme(\mathbb{F})$ converges to a measure $\mu$. Then for any $\epsilon >0$ and any integer $r >0$ there exists an integer $N$ such that $\mu_n(U_r^\mu) > 1 - \epsilon$ for all $n\geq N$. 
\end{lem}
\begin{proof} 
By definition, for any $r > 0$ we have $\supp(\mu) \subseteq U_r^\mu$ and so $\mu(U_r^\mu) = 1$. By the Portmanteau Theorem \cite[Theorem 2.1]{billingsley2013convergence}, $\mu_n \to \mu$ as $n \to \infty$ if and only if $\liminf_{n \to \infty} (\mu_n(U)) \ge \mu(U)$ for all open sets $U$ in $\Sub(\mathbb{F})$. Therefore, $\liminf_{n \to \infty} (\mu_n(U_r^\mu)) \ge 1$ which proves the result.
\end{proof}

We now have all the prerequisites needed to prove Proposition \ref{rev}. The general idea of the proof will be as follows: We use hyperfiniteness to break our Schreier graphs into components of at most a certain size. Then, using convergence of the associated IRSs and the cosoficity of $\mu$, we find finite-index subgroups whose coset Schreier graphs contain copies of these components.

\begin{propn} \label{rev}
Let $\mu \in \prme_{\cogen}(\Gamma)$ and let $(X_n)$ be a convergent sequence of finite $\mathbb{F}$-sets with limiting IRS $\mu$. Suppose the sequence of graphs $(\sch(X_n))$ is hyperfinite. Then there exists a sequence $(Y_n)$ of finite $\Gamma$-sets such that $D(X_n, Y_n) \to 0$. 
\end{propn}
\begin{proof}
Let us denote the graphs $\mathcal{G}_n =\sch(X_n)$. Since the sequence $(\mathcal{G}_n)$ is hyperfinite, for each $m \in \mathbb{N}$, there exists an integer $r_m>0$ such that for every $n \in \mathbb{N}$ there is a subset of vertices $R^m(X_n) \subseteq X_n$ satisfying 
\begin{equation*}
\frac{\lvert R^m(X_n) \rvert}{\lvert X_n \rvert } < \frac{1}{m}
\end{equation*}
and such that removing all edges incident to $R^m(X_n)$ in $\mathcal{G}_n$ results in a graph in which every connected component has at most $r_m$ vertices.

For all $n \in \mathbb{N}$ let $\mu_n$ be the associated IRS of $X_n$. By Lemma \ref{U_r}, let $N_m \in \mathbb{N}$ be such that for all $n > N_m$ we have 
\begin{equation*}
\mu_n(U_{2r_m+1}^\mu) > 1 - \frac{1}{m}  
\end{equation*}
and let $I^m(X_n) \subseteq X_n$ be the set of vertices $x$ such that $\Stab_{X_n}(x) \notin U_{2r_m+1}^\mu$. For a fixed $m \in \mathbb{N}$, let $\mathcal{G}_n^m$ be the graph obtained from $\mathcal{G}_n$ by removing the vertices $R^m(X_n) \cup I^m(X_n)$ along with their incident edges. Hence for all $n \in \mathbb{N}$, each connected component of $\mathcal{G}_n^m$ has at most $r_m$ vertices.   

Consider a vertex $x \in X_n$ in a connected component of $\mathcal{G}_n^m$. By the definition of  $U_{2r_m+1}^\mu$, there exists $H \in \supp(\mu)$ such that 
\begin{equation*}
\Stab_{X_n}(x) \cap B_{\mathbb{F}}(2r_m+1) = H \cap B_{\mathbb{F}}(2r_m+1)\text{.}
\end{equation*}
Since $\mu \in \prme_{\cogen}(\Gamma)$, Lemma \ref{co_alt_set} gives $\supp(\mu) \subseteq \overline{\Sub_{\findex}(\Gamma)}$, and so there exists $K \in {\Sub}_{\findex}(\Gamma)$ such that 
\begin{equation*}
K \cap B_{\mathbb{F}}(2r_m+1) = H \cap B_{\mathbb{F}}(2r_m+1)\text{.}
\end{equation*}
Hence, by Lemma \ref{sub_graph},
\begin{equation*}
\sch(\mathbb{F}/ \Stab_{X_n}(x))[B_{\mathbb{F}/ \Stab_{X_n}(x)}(\Stab_{X_n}(x),r_m)] \cong \sch(\mathbb{F}/ K)[B_{\mathbb{F}/ K}(K,r_m)]\text{.}
\end{equation*}
Therefore, by Lemma \ref{stab_X}, there is an embedding of the connected component of $\mathcal{G}_n^m$ containing $x$ into $\sch(\mathbb{F}/ K)$.

Let $Y_n^m$ be the $\Gamma$-set defined by the disjoint union of the $\Gamma$-sets $\mathbb{F}/ K$ for which each connected component of $\mathcal{G}_n^m$ embeds, and $\lvert R^m(X_n) \cup I^m(X_n) \rvert$ many copies of the trivial action on the one point set. Define $f_n^m \colon X_n \to Y_n^m$ to be the injection that sends the vertices of each connected component of $\mathcal{G}_n^m$ to the vertices of each $\sch(\mathbb{F}/ K)$ that correspond to the embedding, and each vertex in $R^m(X_n) \cup I^m(X_n)$ to a unique trivial action on the one point set. Therefore, for all $n > N_m$,
\begin{align*}
    \Vert f_n^m \Vert_{\flex} & \le \frac{1}{\lvert S \rvert \lvert X_n \rvert} \big( 2 \lvert S \rvert  \lvert R^m(X_n) \rvert  + 2 \lvert S \rvert  \lvert I^m(X_n) \rvert \big) \\
    & \le 2 \left( \frac{\lvert R^m(X_n) \rvert }{\lvert X_n \rvert} + \frac{\lvert I^m(X_n) \rvert}{\lvert X_n \rvert} \right) \\
    & \le 2 \left( \frac{1}{m} + \frac{1}{m} \right) = \frac{4}{m}\text{.}
\end{align*}
By increasing the $N_m$ if necessary, we may assume that $(N_m)$ is strictly increasing. Let $Y_n$ be defined as $Y_n^m$ for $n \in (N_m, N_{m+1}]$ and arbitrary for $n \le N_1$. Therefore, $D(X_n, Y_n) \leq \Vert f_n^m \Vert_{\flex} \leq 4/m$ whenever $n \in (N_m, N_{m+1}]$, and so  $D(X_n, Y_n) \to 0$.  
\end{proof}

\begin{thm} \label{am_supp}
Let $\Gamma$ be amenable. Then $\Gamma$ is $\Perm_{\pvf}$-stable (resp. $\Perm_{\pvf}^{\local}$-stable) if and only if $\Gamma$ is $\coso_{\vf}$-stable (resp. $\coso_{\vf}^{\local}$-stable). 
\end{thm}
\begin{proof}
If $\Gamma$ is $\Perm_{\pvf}$-stable (resp. $\Perm_{\pvf}^{\local}$-stable), then $\Gamma$ is $\coso_{\vf}$-stable (resp. $\coso_{\vf}^{\local}$-stable) by Theorem \ref{VFS_forward}.

Let $(X_n)$ be a convergent stability-challenge of $\Gamma$ with limiting IRS $\mu$. This means $\mu \in \IRS_{\coF}(\Gamma)$ by Lemma \ref{stab_chal_lim}. Since $\Gamma$ is amenable, the sequence $(\sch(X_n))$ is hyperfinite by Proposition \ref{x_hyp}.

Suppose $\Gamma$ is $\coso_{\vf}$-stable. Then $\mu \in \prme_{\cogen}(\Gamma)$. By Proposition \ref{rev}, there exists a very-flexible-solution to $(X_n)$. By Lemma \ref{only_convergent}, $\Gamma$ is $\Perm_{\pvf}$-stable.

Now suppose $\Gamma$ is $\coso_{\vf}^{\local}$-stable. Then $\mu \in \prme_{\cogen}^{\local}(\Gamma)$. Fix a truncated approximation $(\Gamma_m)$ of $\Gamma$. By definition, $\mu \in \prme_{\cogen}(\Gamma_m)$ for all $m \in \mathbb{N}$. By Proposition \ref{rev}, for each $m \in \mathbb{N}$ there exists a sequence of finite $\Gamma_m$-sets $(Y_n^m)_{n \in \mathbb{N}}$ such that $D(X_n, Y_n^m) \to 0$ as $n \to \infty$. For each $m$ choose $N_m$ such that $D(X_n, Y_n^m) < 1/m$ whenever $n \geq N_m$. By increasing the $N_m$ if necessary, assume that $(N_m)$ is strictly increasing. Define $f \colon \mathbb{N} \to \mathbb{N}$ by $f(n)=m$ whenever $n \in [N_m, N_{m+1})$, and $f(n)=1$ for $n < N_1$. Then $f$ is nondecreasing, $f(n) \to \infty$, and $D(X_n, Y_n^{f(n)}) \to 0$. Since $f$ is nondecreasing and tends to infinity, $(\Gamma_{f(n)})$ is a truncated approximation of $\Gamma$. Therefore $(Y_n^{f(n)})$ is a local $\Gamma$-set and hence a very-flexible-local-solution to $(X_n)$.  By Lemma \ref{only_convergent}, $\Gamma$ is $\Perm_{\pvf}^{\local}$-stable. 
\end{proof}

\begin{proof}[Proof of Theorem \ref{main}]
If $\Gamma$ is $\Perm_{\pvf}$-stable, then $\Gamma$ is $\coso_{\vf}$-stable by Theorem \ref{VFS_forward}. By the definition of $\coso_{\vf}$-stability, we have $\IRS_{\coF}(\Gamma) \subseteq \prme_{\cogen}(\Gamma)$. This proves \textup{(i)}.

If $\Gamma$ is amenable, then $\IRS(\Gamma) = \IRS_{\coF}(\Gamma)$ by Proposition \ref{Am_all_co}. Then, by Theorem \ref{am_supp}, $\Gamma$ is $\Perm_{\pvf}$-stable if and only if $\IRS(\Gamma) \subseteq \prme_{\cogen}(\Gamma)$. This proves \textup{(ii)}.  
\end{proof}

We also obtain an analogous local version of Theorem \ref{main}. 

\Needspace{7\baselineskip}
\begin{thm} \label{local_thm_1.4}
Let $\Gamma$ be a finitely generated group.
\begin{itemize}
\item[\textup{(i)}] If $\Gamma$ is $\Perm_{\pvf}^{\local}$-stable, then $\IRS_{\coF}(\Gamma) \subseteq \prme_{\cogen}^{\local}(\Gamma)$.  
\item[\textup{(ii)}] Suppose $\Gamma$ is amenable. Then $\Gamma$ is $\Perm_{\pvf}^{\local}$-stable if and only if $\IRS(\Gamma) \subseteq \prme_{\cogen}^{\local}(\Gamma)$.
\end{itemize}
\end{thm}
\begin{proof}
If $\Gamma$ is $\Perm_{\pvf}^{\local}$-stable, then it is $\coso_{\vf}^{\local}$-stable by Theorem \ref{VFS_forward}. By definition, this means $\IRS_{\coF}(\Gamma) \subseteq \prme_{\cogen}^{\local}(\Gamma)$, proving \textup{(i)}.

If $\Gamma$ is amenable, Proposition \ref{Am_all_co} gives $\IRS(\Gamma) = \IRS_{\coF}(\Gamma)$. Thus Theorem \ref{am_supp} and the definition of $\coso_{\vf}^{\local}$-stability prove \textup{(ii)}. 
\end{proof}

\section{LERF and UAFI}

Recall from the Introduction that a subgroup $H$ of $\Gamma$ is separable in $\Gamma$ if $H$ is equal to the intersection of all finite-index subgroups of $\Gamma$ containing $H$, and if every finitely generated subgroup of $\Gamma$ is separable in $\Gamma$ we say $\Gamma$ is LERF. We will characterise what it means for $\Gamma$ to be LERF in terms of $\Sub(\Gamma)$, that is, the space of subgroups of $\Gamma$ equipped with the Chabauty topology.

\begin{lem} \label{pro_cl}
Suppose $H$ is a finitely generated subgroup of $\Gamma$. Then $H \in \overline{\Sub_{\findex}(\Gamma)}$ if and only if $H$ is separable in $\Gamma$.
\end{lem}
\begin{proof}
Let $T$ be a finite generating set of $H$. Suppose first that $H \in \overline{\Sub_{\findex}(\Gamma)}$. For every $g \in \Gamma \smallsetminus H$, the set $U_{T,g} = \{ K \leq \Gamma \mid T \subseteq K,\ g \notin K \}$ is an open neighbourhood of $H$ in $\Sub(\Gamma)$. Hence it contains some finite-index subgroup $K_g$. Since $T \subseteq K_g$, we have $H \subseteq K_g$, while $g \notin K_g$. Thus $H$ is separable in $\Gamma$. 

Conversely, suppose that $H$ is separable in $\Gamma$. Let $E \subseteq \Gamma$ be finite. For each $g \in E \smallsetminus H$, choose a finite-index subgroup $K_g \leq \Gamma$ such that $H \subseteq K_g$ and $g \notin K_g$. Define 
\begin{equation*}
K = \bigcap_{g \in E \smallsetminus H}K_g\text{,}
\end{equation*}
where the empty intersection is understood to be $\Gamma$. Then $K$ has finite index and contains $H$. Moreover, every element of $E \smallsetminus H$ lies outside $K$, and therefore $K \cap E = H \cap E$. Since $E$ was arbitrary, $H \in \overline{\Sub_{\findex}(\Gamma)}$.  
\end{proof}

\begin{propn} \label{LERF_cl}
The group $\Gamma$ is LERF if and only if $\overline{\Sub_{\findex}(\Gamma)}= \Sub(\Gamma)$.
\end{propn}
\begin{proof}
Suppose $\overline{\Sub_{\findex}(\Gamma)} = \Sub(\Gamma)$. Then every finitely generated subgroup of $\Gamma$ belongs to $\overline{\Sub_{\findex}(\Gamma)}$, and hence is separable in $\Gamma$ by Lemma \ref{pro_cl}. Therefore $\Gamma$ is LERF.

Conversely, suppose $\Gamma$ is LERF. Let $H \leq \Gamma$ and let $E \subseteq \Gamma$ be finite. Define $L = \langle H \cap E \rangle$. Since $L$ is finitely generated, $L$ is separable in $\Gamma$. By Lemma \ref{pro_cl}, $L \in \overline{\Sub_{\findex}(\Gamma)}$. Consequently, there exists a finite-index subgroup $K \leq \Gamma$ such that $K \cap E = L \cap E$. Since $H \cap E \subseteq L \leq H$, we have $L \cap E = H \cap E$. Therefore  $K \cap E = H \cap E$. Since $E$ was arbitrary, $H \in \overline{\Sub_{\findex}(\Gamma)}$. Thus $\overline{\Sub_{\findex}(\Gamma)}= \Sub(\Gamma)$.        
\end{proof}

\subsection{UAFI} \label{UAFI_section}

Let $H$ be a subgroup of $\Gamma$. We say $H$ is  \emph{approximately of finite index} (AFI) in $\Gamma$ if, for every finitely presented group $P$ and every homomorphism $\rho \colon P \to \Gamma$, we have $\rho^{-1}(H) \in \overline{\Sub_{\findex}(P)}$. Let $\Sub_{\AFI}(\Gamma)$ denote the set of subgroups of $\Gamma$ that are AFI in $\Gamma$.      

\begin{defn}
The group $\Gamma$ is \emph{universally approximately of finite index} (UAFI) if every subgroup of $\Gamma$ is AFI in $\Gamma$, that is, if
\begin{equation*}
\Sub_{\AFI}(\Gamma) = \Sub(\Gamma) \text{.}
\end{equation*}  
\end{defn}

The notion of AFI subgroups was introduced by Cornulier in \cite{cornulier2014subgroups}. In \cite[Section 2]{cornulier2014subgroups} the following simple properties were shown: The set $\Sub_{\AFI}(\Gamma)$ is closed (and hence compact) in $\Sub(\Gamma)$ and $\overline{\Sub_{\findex}(\Gamma)} \subseteq \Sub_{\AFI}(\Gamma)$. If $\Gamma$ is finitely presented, then $\overline{\Sub_{\findex}(\Gamma)} = \Sub_{\AFI}(\Gamma) $. 

By Proposition \ref{LERF_cl}, every LERF group is UAFI, and being LERF is equivalent to being UAFI for finitely presented groups. See \cite{jw26part2} for examples of UAFI groups, including amenable ones, that are not residually finite. Recall that $\Gamma$ has the fixed finitely generated free presentation $\pi \colon \mathbb{F} \twoheadrightarrow \Gamma$.

\begin{lem} \label{AFI_kernel}
Let $\Gamma$ be a finitely generated group, and let $H \leq \Gamma$. Then $H$ is AFI in $\Gamma$ if and only if there exists a sequence $(K_n)$ of finite-index subgroups of $\mathbb{F}$ such that $(K_n)$ converges to $\pi^{-1}(H)$ in $\Sub(\mathbb{F})$ and, for every finite subset $E \subseteq \ker(\pi)$, there exists $N \in \mathbb{N}$ such that $\langle \langle E \rangle \rangle \le K_n$ for all $n \ge N$.
\end{lem}
\begin{proof}
For the forward direction, see that \textup{(i)} implies \textup{(iii)} in \cite[Lemma 2.7]{cornulier2014subgroups}. For the backward direction, see that \textup{(iv)} implies \textup{(i)} in \cite[Lemma 2.7]{cornulier2014subgroups}.    
\end{proof}

\subsection{Very-flexible-stability and IRS support}

Recall that, by Lemma \ref{co_alt_set},
\begin{equation*}
\prme_{\cogen}(\Gamma) = \left\{ \mu \in \prme(\Gamma) \mid \supp(\mu) \subseteq \overline{\Sub_{\findex}(\Gamma)}\right\}\text{.}
\end{equation*}

\begin{lem} \label{supp_AFI}
The group $\Gamma$ satisfies 
\begin{equation*}
\prme_{\cogen}^{\local}(\Gamma) = \left\{ \mu \in \prme(\Gamma) \mid \supp(\mu) \subseteq \Sub_{\AFI}(\Gamma)\right\}\text{.}
\end{equation*}
\end{lem}
\begin{proof}
Let $(E_m)$ be a nested exhaustive sequence of finite subsets of $\ker (\pi)$ and $(\Gamma_m)$ the associated truncated approximation of $\Gamma$.

Suppose $\mu \in \prme_{\cogen}^{\local}(\Gamma)$. By Lemma \ref{local_alt} there exists a sequence of measures $(\mu_m)$ in $\prme(\mathbb{F})$ converging to $\mu$ such that $\mu_m \in \prme_{\findex}(\Gamma_m)$ for each $m \in \mathbb{N}$. Consider a subgroup $H \in \supp(\mu)$. Recall the embeddings $\Sub(\Gamma) \subseteq \ldots \subseteq \Sub(\Gamma_{2}) \subseteq \Sub(\Gamma_{1}) \subseteq \Sub(\mathbb{F})$ and $\prme_{\findex}(\Gamma) \subseteq \ldots \subseteq \prme_{\findex}(\Gamma_{2}) \subseteq \prme_{\findex}(\Gamma_{1}) \subseteq \prme_{\findex}(\mathbb{F})$. Therefore $\mu \in \prme_{\cogen}(\Gamma_m)$ for all $m \in \mathbb{N}$, and so Lemma \ref{co_alt_set} gives $H \in \overline{\Sub_{\findex}(\Gamma_m)}$ for all $m \in \mathbb{N}$. Hence, for each $m \in \mathbb{N}$, there exists a sequence $(H_n^m)_{n \in \mathbb{N}}$ of finite-index subgroups of $\Gamma_m$ such that $(H_n^m)_{n \in \mathbb{N}}$ converges to $H$ in $\Sub(\mathbb{F})$. By a diagonal argument, there exists a strictly increasing function $f \colon \mathbb{N} \to \mathbb{N}$ such that $(H_{f(m)}^m)$ converges to $H$ in $\Sub(\mathbb{F})$. For every finite subset $E \subseteq \ker(\pi)$, there exists $M \in \mathbb{N}$ such that $E \subseteq E_m$ for all $m \geq M$, and so $\langle \langle E \rangle \rangle \leq \langle \langle E_m \rangle \rangle \leq H_{f(m)}^m$ for all $m \geq M$. Recall from the embeddings $\Sub(\Gamma_m) \subseteq \Sub(\mathbb{F})$ that $(H_{f(m)}^m)$ is a sequence of finite-index subgroups of $\mathbb{F}$, and that $\pi^{-1}(H)$ is identified with $H$ in $\Sub(\mathbb{F})$. By Lemma \ref{AFI_kernel}, $H$ is AFI in $\Gamma$. Since $H \in \supp(\mu)$ was arbitrary, $\supp(\mu) \subseteq \Sub_{\AFI}(\Gamma)$.

Let $\nu$ be a finitely supported measure in $\prme(\Gamma)$ whose atoms belong to $\Sub_{\AFI}(\Gamma)$. Write its set of atoms as $\{H_1, \ldots , H_n\}$, so that 
\begin{equation*}
 \nu = \sum_{i=1}^n \nu(\{H_i \}) \delta_{H_i}\text{.}
\end{equation*}
Since each $H_i$ is AFI in $\Gamma$, Lemma \ref{AFI_kernel} gives a sequence $(K_j^i)_{j \in \mathbb{N}}$ of finite-index subgroups of $\mathbb{F}$ that converges to $H_i$ in $\Sub(\mathbb{F})$ and, for every finite subset $E \subseteq \ker(\pi)$, there exists $N \in \mathbb{N}$ such that $\langle \langle E \rangle \rangle \le K_j^i$ for all $j \ge N$. After passing to subsequences and relabelling, we may assume that $\langle \langle E_m \rangle \rangle \le K_j^i$ for all $j \geq m$. Define the measures  
\begin{equation*}
\nu_m = \sum_{i=1}^n \nu(\{H_i \}) \delta_{K_m^i}\text{.}
\end{equation*}
Since $(\nu_m)$ converges to $\nu$ and $\nu_m \in \prme_{\findex}(\Gamma_m)$ for each $m \in \mathbb{N}$, it follows that $\nu \in \prme_{\cogen}^{\local}(\Gamma)$ by Lemma \ref{local_alt}.

Since $\Sub_{\AFI}(\Gamma)$ is a closed subspace of the compact metrisable space $\Sub(\Gamma)$, finitely supported probability measures on $\Sub_{\AFI}(\Gamma)$ are dense in the space of all probability measures on $\Sub_{\AFI}(\Gamma)$ (see, for example, \cite[Theorem 15.10]{aliprantis2006infinite}).    

Now suppose $\mu \in \prme(\Gamma)$ and $\supp(\mu) \subseteq \Sub_{\AFI}(\Gamma)$. We have shown that there exists a sequence $(\nu_n)$ of finitely supported measures in $\prme(\Gamma)$ with atoms in $\Sub_{\AFI}(\Gamma)$ such that $(\nu_n)$ converges to $\mu$. We have already shown $\nu_n \in  \prme_{\cogen}^{\local}(\Gamma)$ for each $n \in \mathbb{N}$. By Lemma \ref{indep_local}, the subspace $\prme_{\cogen}^{\local}(\Gamma)$ is closed; hence $\mu \in \prme_{\cogen}^{\local}(\Gamma)$.        
\end{proof}

For $A \subseteq \prme(\Gamma)$, write  
\begin{equation*}
\supp(A) = \bigcup_{\mu \in A}\supp(\mu)
\end{equation*}
for the union of the supports of the measures in $A$.

\begin{lem} \label{supp_to_sub}
Let $\Gamma$ be a finitely generated group.
\begin{itemize}
\item[\textup{(i)}] The group $\Gamma$ is $\coso_{\vf}$-stable if and only if $\supp ( \IRS_{\coF}(\Gamma)  ) \subseteq \overline{\Sub_{\findex}(\Gamma)}$.    
\item[\textup{(ii)}] The group $\Gamma$ is $\coso_{\vf}^{\local}$-stable if and only if $\supp ( \IRS_{\coF}(\Gamma)  ) \subseteq \Sub_{\AFI}(\Gamma)$.         
\item[\textup{(iii)}] If $\Gamma$ is amenable, then $\Gamma$ is $\Perm_{\pvf}$-stable if and only if $\supp ( \IRS(\Gamma)) \subseteq \overline{\Sub_{\findex}(\Gamma)}$.  
\item[\textup{(iv)}] If $\Gamma$ is amenable, then $\Gamma$ is $\Perm_{\pvf}^{\local}$-stable if and only if $\supp ( \IRS(\Gamma)) \subseteq \Sub_{\AFI}(\Gamma)$.     
\end{itemize}
\end{lem}
\begin{proof}
By Lemmas \ref{co_alt_set} and \ref{supp_AFI}, we have 
\begin{equation*}
\prme_{\cogen}(\Gamma) = \left\{ \mu \in \prme(\Gamma) \mid \supp(\mu) \subseteq \overline{\Sub_{\findex}(\Gamma)}\right\}  \text{, }  \prme_{\cogen}^{\local}(\Gamma) = \left\{ \mu \in \prme(\Gamma) \mid \supp(\mu) \subseteq \Sub_{\AFI}(\Gamma)\right\}
\end{equation*}
and so \textup{(i)} and \textup{(ii)} follow from the definitions of $\coso_{\vf}$-stability and $\coso_{\vf}^{\local}$-stability. If $\Gamma$ is amenable, then $\IRS(\Gamma) = \IRS_{\coF}(\Gamma)$ by Proposition \ref{Am_all_co}. Therefore, by Theorem \ref{am_supp}, \textup{(i)} and \textup{(ii)} imply \textup{(iii)} and \textup{(iv)}, respectively.  
\end{proof}

\begin{thm} \label{LERF_UAFI}
Let $\Gamma$ be a finitely generated group.
\begin{itemize}
\item[\textup{(i)}] If $\Gamma$ is LERF (resp. UAFI), then $\Gamma$ is $\coso_{\vf}$-stable (resp. $\coso_{\vf}^{\local}$-stable).  
\item[\textup{(ii)}] If $\Gamma$ is amenable and LERF (resp. UAFI), then $\Gamma$ is $\Perm_{\pvf}$-stable (resp. $\Perm_{\pvf}^{\local}$-stable).          
\end{itemize}  
\end{thm}
\begin{proof}
Suppose $\Gamma$ is LERF (resp. UAFI). Then $\overline{\Sub_{\findex}(\Gamma)}=\Sub(\Gamma)$ by Proposition \ref{LERF_cl} (resp. $\Sub_{\AFI}(\Gamma) = \Sub(\Gamma)$ by definition). Therefore, $\supp ( \IRS(\Gamma)) \subseteq \overline{\Sub_{\findex}(\Gamma)}$ (resp. $\supp ( \IRS(\Gamma)) \subseteq \Sub_{\AFI}(\Gamma)$). Lemma \ref{supp_to_sub} now gives the desired results.
\end{proof}

Theorem \ref{fg+am+lerf-vf} follows from Theorem \ref{LERF_UAFI}\textup{(ii)}. 

\begin{ex}
The converses of all the implications in Theorem \ref{LERF_UAFI} fail. For example, for any $n \in \mathbb{Z}$ with $\lvert n \rvert \ge 2$ the Baumslag--Solitar group $\mathrm{BS}(1,n)$ is amenable and $\Perm$-stable \cite[Corollary 8.4 and its proof]{BeckerLubotzkyThom:2019}. In particular, the group is $\Perm_{\pvf}$-stable (and $\Perm_{\pvf}^{\local}$-stable). By Theorem \ref{VFS_forward}, the group is also $\coso_{\vf}$-stable (and $\coso_{\vf}^{\local}$-stable). This group is not LERF \cite[Theorem 2]{wong1993subgroup}. Since LERF and UAFI are equivalent for finitely presented groups, it is also not UAFI. 
\end{ex}

\begin{ex}
The amenability assumption in Theorem \ref{LERF_UAFI}\textup{(ii)} cannot be omitted. For example, for any $n,m \in \mathbb{Z}$ with $\lvert n \rvert = \lvert m \rvert \ge 2$, the Baumslag--Solitar group $\mathrm{BS}(m,n)$ is LERF \cite[Theorem 2]{wong1993subgroup}, and hence also UAFI. This group is not $\Perm_{\pvf}$-stable by \cite[Corollary B]{IOANA2020108729}. Since local and non-local stability coincide for finitely presented groups, it is also not $\Perm_{\pvf}^{\local}$-stable. 
\end{ex}

\begin{lem} \label{am_al_nor}
Let $\Gamma$ be amenable and $\Perm_{\pvf}$-stable. Suppose $H$ is a finitely generated almost-normal subgroup of $\Gamma$. Then $H$ is separable in $\Gamma$. 
\end{lem}
\begin{proof}
Since $H$ is almost-normal, we can define $\mu \in \IRS(\Gamma)$ by the uniform distribution on the finitely many conjugates of $H$ in $\Gamma$. By Lemma \ref{supp_to_sub}\textup{(iii)}, $\supp ( \mu) \subseteq \overline{\Sub_{\findex}(\Gamma)}$. Since $H \in \supp ( \mu)$, it follows that $H \in \overline{\Sub_{\findex}(\Gamma)}$. Since $H$ is finitely generated, Lemma \ref{pro_cl} implies that $H$ is separable in $\Gamma$. 
\end{proof}

\begin{defn} \label{abel_def_gp}
For any prime $p$, the Abels group $A_p$ is defined as 
\begin{equation*}
A_p=\left\{ \left(\begin{array}{cccc}
1 & * & * & *\\
 & p^{m} & * & *\\
 &  & p^{n} & *\\
 &  &  & 1
\end{array}\right)\mid m,n\in\mathbb{Z}\right\} \leq\GL_{4}\left(\mathbb{Z}\left[\frac{1}{p}\right]\right)\text{.}
\end{equation*}
\end{defn}

\begin{thm} \label{able}
For any prime $p$, the Abels group $A_p$ is finitely presented, amenable and residu\-ally finite, but not $\Perm_{\pvf}^{\local}$-stable.
\end{thm}
\begin{proof}
By the proof of \cite[Corollary 8.7]{BeckerLubotzkyThom:2019}, $A_p$ is finitely presented, amenable and residually finite, and contains a finitely generated almost-normal subgroup that is not separable. Hence, by Lemma \ref{am_al_nor}, $A_p$ is not $\Perm_{\pvf}$-stable. Since $A_p$ is finitely presented, it is also not $\Perm_{\pvf}^{\local}$-stable.     
\end{proof}

Theorem \ref{abels-not-vf} follows immediately from Theorem \ref{able}.

\section{Stability spectrum} \label{spectrum_section}

For an $\mathbb{F}$-set $X$, we write $w \cdot_X x$ for $w \cdot x$, where $x \in X$ and $w \in \mathbb{F}$, when we wish to specify the underlying $\mathbb{F}$-set.   

Suppose $X$ is finite and $V \subseteq X$. Fix a generator $s \in S$. Since $s$ permutes the finite set $X$, the number of elements $x \in V$ such that $s \cdot_X x \in X \smallsetminus V$ is equal to the number of elements $x \in X \smallsetminus V$ such that $s \cdot_X x \in V$. That is,   
\begin{equation*}
\lvert \{ x \in V \mid s \cdot_X x \in X \smallsetminus V\} \rvert = \lvert \{ x \in X \smallsetminus V \mid s \cdot_X x \in V\} \rvert \text{.}
\end{equation*} 
We can therefore choose a bijection $\phi_s \colon V \to V$ such that $\phi_s(x) = s \cdot_X x$ if $s \cdot_X x \in V$. Let us define an action of $\mathbb{F}$ on $V$ by $s \cdot_V x = \phi_s(x)$ for all $s \in S$ and extending by the universal property of the free group. Any $\mathbb{F}$-action on $V$ obtained in this way will be called a \emph{subset action} of $X$. 

\subsection{Stability-challenges and subset actions}

Let $(X_n)$ and $(Y_n)$ be stability-challenges of $\Gamma$ such that $\lvert X_n \rvert < \lvert Y_n \rvert$ for every $n \in \mathbb{N}$, $D(X_n,Y_n) \to 0$ as $n \to \infty$, and
\begin{equation*}
\limsup_{n \rightarrow \infty}\frac{\lvert X_n \rvert}{\lvert Y_n \rvert}\in [0,1)\text{.}
\end{equation*}
For each $n \in \mathbb{N}$, choose $f_n \in \inj(X_n, Y_n)$ such that $\|f_n\|_{\flex} \to 0$. Define $Z_n = f_n(X_n)$ and $V_n=Y_n \smallsetminus Z_n$. Therefore, 
\begin{equation*} \label{bounded_V}
\liminf_{n \rightarrow \infty}\frac{\lvert V_n \rvert}{\lvert Y_n \rvert}\in (0,1]\text{.}
\end{equation*} 
Equip $V_n$ with a subset action of $Y_n$ for every $n \in \mathbb{N}$. Let us denote the natural inclusion of $V_n$ into $Y_n$ by $\iota_n$ for each $n \in \mathbb{N}$. For each $s \in S$, we have  
\begin{align*}
\Pr_{x\in V_n}\left(s\cdot_{V_n} x\neq s\cdot_{Y_n} x\right) & = \frac{1}{|V_n|}\left| \{ x \in V_n \mid s \cdot_{Y_n} x \in Z_n \} \right| \\
& = \frac{1}{|V_n|}\left| \{ x \in Z_n \mid s \cdot_{Y_n} x \in V_n \} \right| \\
& = \frac{1}{|V_n|}\left| \{ x \in X_n \mid s \cdot_{Y_n} f_n(x) \in V_n \} \right|\\
& \le \frac{1}{|V_n|} \left| \{ x \in X_n \mid f_n(s \cdot_{X_n}x) \neq s \cdot_{Y_n} f_n(x) \} \right| \quad \text{(as }f_n(s \cdot_{X_n}x) \in Z_n\text{)}
\\
& \leq \frac{|X_n|}{|V_n|}\Pr_{x\in X_n}\left(f_n\left(s\cdot_{X_n} x\right)\neq s\cdot_{Y_n} f_n\left(x\right)\right) \\
& \leq \left(\frac{|X_n|}{|Y_n|}\right)\left(\frac{|Y_n|}{|V_n|}\right) \underbrace{\Pr_{x\in X_n}\left(f_n\left(s\cdot_{X_n} x\right)\neq s\cdot_{Y_n} f_n\left(x\right)\right)}_{\to 0 \text{ as } n \to \infty}\text{.}
\end{align*}
Since the sequences $\left( \frac{|Y_n|}{|V_n|} \right)$ and $\left( \frac{|X_n|}{|Y_n|} \right)$ are bounded above, the natural inclusions satisfy $\|\iota_n\|_{\flex} \to 0$. Therefore, $D(V_n,Y_n) \to 0$.   

For every $s \in S$, note that
\begin{equation*}
\Pr_{x\in V_n}\left(s^{-1}\cdot_{V_n} x\neq s^{-1}\cdot_{Y_n} x\right)=\Pr_{x\in V_n}\left(s\cdot_{V_n} x\neq s\cdot_{Y_n} x\right)\text{.}
\end{equation*}
Fix $r\in\ker(\pi)$, and write $r=t_\ell\cdots t_1$, where $t_j\in S^{\pm1}$. Repeated application of Lemma \ref{equal} gives 
\begin{equation*}
\Pr_{x\in V_n}\left(r\cdot_{V_n} x\neq r\cdot_{Y_n} x\right) \leq \sum_{j=1}^{\ell} \underbrace{\Pr_{x\in V_n}\left(t_j\cdot_{V_n} x\neq t_j\cdot_{Y_n} x\right)}_{\to 0 \text{ as } n \to \infty}\text{.}
\end{equation*}
Therefore,
\begin{equation*}
\Pr_{x\in V_n}\left(r\cdot_{V_n} x\neq  x\right) \leq \underbrace{\Pr_{x\in V_n}\left(r\cdot_{V_n} x\neq r\cdot_{Y_n} x\right)}_{\to 0 \text{ as } n \to \infty} + \frac{|Y_n|}{|V_n|} \underbrace{\Pr_{x\in Y_n}\left(r\cdot_{Y_n} x\neq  x\right)}_{\to 0 \text{ as } n \to \infty}\text{.}    
\end{equation*}
The first term tends to zero by the preceding estimate, while the second tends to zero because $(Y_n)$ is a stability-challenge and $\left( \frac{|Y_n|}{|V_n|} \right)$ is bounded above. Therefore, $(V_n)$ is a stability-challenge of $\Gamma$.

\begin{rmrk} \label{remark_XV}
Two nonempty finite $\mathbb{F}$-sets $X$ and $V$ naturally define an $\mathbb{F}$-action on $X\sqcup V$ by 
\begin{equation*}
w \cdot_{X\sqcup V} x =
\begin{cases}
w \cdot_{X} x & \text{if } x \in X \\
w \cdot_{V} x & \text{if } x \in V 
\end{cases}
\qquad \text{for all }x \in X\sqcup V \text{, }w \in \mathbb{F},
\end{equation*}
and for any $r \in \mathbb{F}$, we observe that
\begin{equation*}
   \Pr_{x\in X\sqcup V}\left(r\cdot_{X\sqcup V} x \neq x \right) \le \Pr_{x\in X}\left(r\cdot_{X} x \neq x \right) + \Pr_{x\in V}\left(r\cdot_{V} x \neq x \right)\text{.}
\end{equation*}
\end{rmrk}

Applying Remark \ref{remark_XV} to the stability-challenges $(X_n)$ and $(V_n)$ constructed above, we see that $(X_n \sqcup V_n)$ is also a stability-challenge of $\Gamma$. Define a bijection $\phi_n \colon X_n\sqcup V_n \to Y_n$ by 
\begin{equation*}
\phi_n(x) =
\begin{cases}
f_n(x) & \text{if } x \in X_n \\
x & \text{if } x \in V_n
\end{cases}
\end{equation*}
Then, for all $n \in \mathbb{N}$, 
\begin{equation*}
\|\phi_n\|_{\flex} \le \|f_n\|_{\flex} +  \|\iota_n\|_{\flex}\text{.}
\end{equation*}
Since $\|f_n\|_{\flex} \to 0$ and $\|\iota_n\|_{\flex} \to 0$, we conclude that $\|\phi_n\|_{\flex} \to 0$ and hence 
\begin{equation*}
d_{\gen}(X_n\sqcup V_n, Y_n) \to 0\text{.}
\end{equation*}
We have proved the following Lemma.

\begin{lem} \label{complement}
Suppose $(X_n)$ and $(Y_n)$ are stability-challenges of $\Gamma$ such that $\lvert X_n \rvert < \lvert Y_n \rvert$ for every $n \in \mathbb{N}$, $D(X_n,Y_n) \to 0$ as $n \to \infty$, and
\begin{equation*}
\limsup_{n \rightarrow \infty}\frac{\lvert X_n \rvert}{\lvert Y_n \rvert}\in [0,1)\text{.}
\end{equation*}
Then there exists another stability-challenge $(V_n)$ of $\Gamma$ such that $\lvert X_n \rvert+\lvert V_n \rvert = \lvert Y_n \rvert$ for all $n \in \mathbb{N}$, $D(V_n,Y_n) \to 0$ and $d_{\gen}(X_n\sqcup V_n, Y_n) \to 0$.  
\end{lem}

\subsection{Stability spectrum and subset actions}

We will prove in Theorem \ref{forward_I} that $\Perm_{\pintervalset}$-stability (resp. $\Perm_{\pintervalset}^{\local}$-stability) implies $\coso_{\intervalset}$-stability (resp. $\coso_{\intervalset}^{\local}$-stability).

\begin{lem} \label{to_t}
Let $(X_n)$ and $(Y_n)$ be stability-challenges of $\Gamma$ such that $\lvert X_n \rvert \le \lvert Y_n \rvert$ for all $n \in \mathbb{N}$ and $D(X_n,Y_n) \to 0$. Suppose that, for some $t \in [0,1]$,  
\begin{equation*}
\frac{\lvert X_n \rvert}{\lvert Y_n \rvert} \to t \quad \text{as } n \to \infty\text{.}
\end{equation*}
Suppose $(X_n)$ and $(Y_n)$ are convergent with limiting IRSs $\mu$ and $\nu$, respectively. Then there exists a convergent stability-challenge $(V_n)$ of $\Gamma$ with limiting IRS $\lambda$ such that $t \mu + (1-t) \lambda = \nu$.   
\end{lem}
\begin{proof}
First assume $t \in [0,1)$. After discarding finitely many terms and reindexing, we may assume that $\lvert X_n \rvert < \lvert Y_n \rvert$ for every $n \in \mathbb{N}$. Lemma \ref{complement} then gives another stability-challenge $(V_n)$ of $\Gamma$ such that  $\lvert X_n \rvert+\lvert V_n \rvert = \lvert Y_n \rvert$ for all $n \in \mathbb{N}$, $D(V_n,Y_n) \to 0$ and $d_{\gen}(X_n\sqcup V_n, Y_n) \to 0$. We note that
\begin{equation*}
\frac{\lvert V_n \rvert}{\lvert Y_n \rvert} \to 1-t \quad \text{as } n \to \infty\text{.} 
\end{equation*}
 By passing to a subsequence, we may assume the associated IRSs of $(V_n)$ converge to an IRS $\lambda$, while the associated IRSs of $(X_n)$ and $(Y_n)$ still converge to $\mu$ and $\nu$, respectively. For all $n \in \mathbb{N}$, denote the associated IRSs of $X_n$ and $V_n$ by $\mu_n$ and $\lambda_n$, respectively. Then, for all $n \in \mathbb{N}$, the associated IRS of $X_n\sqcup V_n$ is equal to 
\begin{equation*}
\frac{\lvert X_n \rvert}{\lvert Y_n \rvert}\mu_n+\frac{\lvert V_n \rvert}{\lvert Y_n \rvert}\lambda_n\text{,}
\end{equation*}
which converges to $t\mu+(1-t)\lambda$ as $n \to \infty$. Since $d_{\gen}(X_n\sqcup V_n, Y_n) \to 0$, Proposition \ref{6.1-6.3} gives $\nu = t\mu+(1-t)\lambda$.  

Now suppose $t=1$. We need to show $\mu = \nu$. By Proposition \ref{conv}, there exists a sequence of subsets $Z_n \subseteq Y_n$ such that $\lvert X_n \rvert = \lvert Z_n \rvert$ for all $n \in \mathbb{N}$ and $\Phi_{Y_n}(Z_n) \to \mu$ as $n \to \infty$. For every $n \in \mathbb{N}$ such that $Y_n \smallsetminus Z_n \neq \varnothing$, the associated IRS of $Y_n$ is equal to  
\begin{equation*}
\nu_n =\frac{\lvert Z_n \rvert}{\lvert Y_n \rvert}\Phi_{Y_n}(Z_n) + \left( 1-\frac{\lvert Z_n \rvert}{\lvert Y_n \rvert} \right) \Phi_{Y_n}(Y_n \smallsetminus Z_n)\text{.}
\end{equation*} 
For every $n \in \mathbb{N}$ such that $Y_n=Z_n$, the associated IRS of $Y_n$ is $\nu_n =\Phi_{Y_n}(Z_n)$. Since 
\begin{equation*}
\frac{\lvert Z_n \rvert}{\lvert Y_n \rvert} \to 1   \quad \text{and} \quad \left( 1-\frac{\lvert Z_n \rvert}{\lvert Y_n \rvert} \right) \to 0\text{,}
\end{equation*}
and $\Phi_{Y_n}(Z_n) \to \mu$, it follows that $\nu_n \to \mu$. Since $\nu_n \to \nu$, we conclude that $\mu = \nu$.  
\end{proof}

\begin{thm} \label{forward_I} 
Let $\intervalset$ be an interval as in equation (\ref{intervalset_def}). If $\Gamma$ is $\Perm_{\pintervalset}$-stable (resp. $\Perm_{\pintervalset}^{\local}$-stable), then $\Gamma$ is $\coso_{\intervalset}$-stable (resp. $\coso_{\intervalset}^{\local}$-stable).
\end{thm}
\begin{proof}
Since the very-flexible cases were proved in Theorem \ref{VFS_forward}, we may assume $\intervalset \subseteq (0,1]$. Let $\mu \in \IRS_{\coF}(\Gamma)$. Since $\mu \in  \IRS_{\cogen}(\mathbb{F})$, there exists a convergent sequence $(X_n)$ of finite $\mathbb{F}$-sets with limiting IRS $\mu$ by Lemma \ref{fin_X}. This sequence $(X_n)$ is a stability-challenge of $\Gamma$ by Lemma \ref{stab_chal_lim}.   

Suppose $\Gamma$ is $\Perm_{\pintervalset}$-stable. By Lemma \ref{only_convergent}, there exists an $\intervalset$-flexible-solution $(Y_n)$ to $(X_n)$. By passing to subsequences, we can assume that
\begin{equation*}
\frac{\lvert X_n \rvert}{\lvert Y_n \rvert} \to t \quad \text{as } n \to \infty
\end{equation*}
for some $t \in \intervalset$, and that the associated IRSs of $(Y_n)$ converge to some measure $\nu$ while the limiting IRS of $(X_n)$ is still $\mu$. Since $(Y_n)$ is a sequence of finite $\Gamma$-sets, we have $\nu \in \IRS_{\cogen}(\Gamma)$. By Lemma \ref{to_t}, there exists a convergent stability-challenge $(V_n)$ of $\Gamma$ with limiting IRS $\lambda$ such that $t \mu + (1-t) \lambda = \nu$. By Lemma \ref{stab_chal_lim}, $\lambda \in \IRS_{\coF}(\Gamma)$. We have shown that $\IRS_{\coF}(\Gamma) = \IRS_{\intervalset}(\Gamma)$, and so $\Gamma$ is $\coso_{\intervalset}$-stable.      

Now suppose $\Gamma$ is $\Perm_{\pintervalset}^{\local}$-stable. By Lemma \ref{only_convergent}, there exists an $\intervalset$-flexible-local-solution $(Y_n)$ to $(X_n)$. Let the sequence of associated IRSs of $(Y_n)$ be $(\nu_n)$. Since $(Y_n)$ is a local $\Gamma$-set, Lemma \ref{local-to-IRS} gives a truncated approximation $(\Gamma_n)$ of $\Gamma$ such that $\nu_n \in \IRS_{\findex}(\Gamma_n)$ for every $n \in \mathbb{N}$. Again, by passing to subsequences, we can assume that
\begin{equation*}
\frac{\lvert X_n \rvert}{\lvert Y_n \rvert} \to t \quad \text{as } n \to \infty
\end{equation*}
for some $t \in \intervalset$, and that the associated IRSs of $(Y_n)$ converge to some measure $\nu$ while the limiting IRS of $(X_n)$ is still $\mu$. By Lemma \ref{stab_chal_lim}, $\nu \in \IRS(\Gamma)$, and so $\nu\in \IRS_{\cogen}^{\local}(\Gamma)$ by Lemma \ref{local_alt}\textup{(ii)}. Again, by Lemma \ref{to_t}, there exists a convergent stability-challenge $(V_n)$ of $\Gamma$ with limiting IRS $\lambda$ such that $t \mu + (1-t) \lambda = \nu$. By Lemma \ref{stab_chal_lim}, $\lambda \in \IRS_{\coF}(\Gamma)$. We have shown that $\IRS_{\coF}(\Gamma) \subseteq \IRS_{\intervalset}^{\local}(\Gamma)$. Since the reverse inclusion holds by definition, we obtain $\IRS_{\coF}(\Gamma) = \IRS_{\intervalset}^{\local}(\Gamma)$ and hence $\Gamma$ is $\coso_{\intervalset}^{\local}$-stable.       
\end{proof}

\subsection{Stability spectrum for amenable groups}

We will prove in Theorem \ref{I_am_case} that, for amenable groups, $\Perm_{\pintervalset}$-stability (resp. $\Perm_{\pintervalset}^{\local}$-stability) is equivalent to $\coso_{\intervalset}$-stability (resp. $\coso_{\intervalset}^{\local}$-stability).

\begin{propn} \label{gen_am_rev}
 Let $\Gamma$ be amenable. Suppose $(X_n)$ and $(Y_n)$ are sequences of finite $\mathbb{F}$-sets such that  $\lvert X_n \rvert = \lvert Y_n \rvert$ for every $n \in \mathbb{N}$, and that both sequences are convergent with limiting IRS $\mu \in \IRS(\Gamma)$. Then $d_{\gen}(X_n, Y_n) \to 0$.    
\end{propn}
\begin{proof}
This is implicitly shown in \cite{BeckerLubotzkyThom:2019}. We use the pseudometric $d_{\stat}$ defined in \cite{BeckerLubotzkyThom:2019}. By \cite[Lemma 6.1\textup{(ii)}]{BeckerLubotzkyThom:2019}, it follows that $d_{\stat}(X_n, Y_n) \to 0$. Since $\Gamma$ is amenable, $(\sch(X_n))$ and $(\sch(Y_n))$ are hyperfinite by Proposition \ref{x_hyp}. In the proof of \cite[Proposition 6.8]{BeckerLubotzkyThom:2019}, the assumption that $(Y_n)$ consists of finite $\Gamma$-sets is used only to show that $(\sch(Y_n))$ is hyperfinite. Therefore, the same proof of \cite[Proposition 6.8]{BeckerLubotzkyThom:2019} completes our proof.        
\end{proof}

\begin{propn} \label{am_finding_I_sol}
Let $(X_n)$ be a convergent sequence of finite $\mathbb{F}$-sets with limiting IRS $\mu$, and $ \lvert X_n \rvert  \to \infty $. Suppose there exist $\lambda \in \IRS_{\cogen}(\mathbb{F})$ and $t \in [0,1]$ such that $\nu = t \mu + (1-t) \lambda \in \IRS_{\coF}(\Gamma)$. Then there exists a convergent sequence $(V_n)$ of finite $\mathbb{F}$-sets with limiting IRS $\lambda$, such that $(X_n \sqcup V_n)$ is a convergent sequence of finite $\mathbb{F}$-sets with limiting IRS $\nu$, and  
\begin{equation*}
\frac{\lvert X_n \rvert}{\lvert X_n \sqcup V_n \rvert} \to t \quad \text{as } n \to \infty\text{.}
\end{equation*} 
\end{propn}
\begin{proof}
Since $ \lvert X_n \rvert  \to \infty $, there exists a sequence $(m_n)$ of positive integers such that $m_n \to \infty$ and
\begin{equation*}
\frac{\lvert X_n \rvert}{\lvert X_n \rvert + m_n} \to t \quad \text{as } n \to \infty\text{.}
\end{equation*}
Since $\lambda \in \IRS_{\cogen}(\mathbb{F})$,  there exists a sequence $(V_n)$ of finite $\mathbb{F}$-sets whose associated IRSs converge to $\lambda$ by Lemma \ref{fin_X}\textup{(i)}. By replacing each $V_n$ with the disjoint union of $n$ copies of $V_n$, which has the same associated IRS, we may assume $\lvert V_n \rvert  \to \infty$. By Lemma \ref{sequ_size}, we can also assume $\lvert V_n \rvert = m_n$ for all $n \in \mathbb{N}$.   

For each $n\in\mathbb N$, let $\mu_n$ and $\lambda_n$ denote the associated IRSs of $X_n$ and $V_n$, respectively. Hence, for each $n \in \mathbb{N}$, the associated IRS of the finite $\mathbb{F}$-set $X_n \sqcup V_n$ is 
\begin{equation*}
\frac{\lvert X_n \rvert}{\lvert X_n \rvert + \lvert V_n \rvert}\mu_n + \frac{\lvert V_n \rvert}{\lvert X_n \rvert + \lvert V_n \rvert}\lambda_n\text{.}
\end{equation*}
Therefore, the associated IRSs of $(X_n \sqcup V_n)$ converge to $\nu = t \mu + (1-t) \lambda \in \IRS_{\coF}(\Gamma)$. 
\end{proof}

\begin{thm} \label{I_am_case} 
Let $\Gamma$ be amenable, and $\intervalset$ an interval as in equation (\ref{intervalset_def}). Then $\Gamma$ is $\Perm_{\pintervalset}$-stable (resp. $\Perm_{\pintervalset}^{\local}$-stable) if and only if $\Gamma$ is $\coso_{\intervalset}$-stable (resp. $\coso_{\intervalset}^{\local}$-stable). 
\end{thm}
\begin{proof}
As the very-flexible cases have been proved by Theorem \ref{am_supp}, we may assume $\intervalset \subseteq (0,1]$. The forward direction has been proved by Theorem \ref{forward_I}. 

Let $(X_n)$ be a convergent stability-challenge of $\Gamma$ with limiting IRS $\mu$. Any subsequence $(X_{n_k})$ for which $\lvert X_{n_k} \rvert$ is bounded above is eventually a sequence of $\Gamma$-sets, and therefore admits a solution. Discarding the indices for which $X_n$ is a $\Gamma$-set, we may assume $ \lvert X_n \rvert \to\infty$. By Lemma \ref{stab_chal_lim}, $\mu \in \IRS_{\coF}(\Gamma)$.

Suppose $\Gamma$ is $\coso_{\intervalset}$-stable. Then there exist $\lambda \in \IRS_{\coF}(\Gamma)$ and $t \in \intervalset$ such that $t \mu +(1-t)\lambda \in \IRS_{\cogen}(\Gamma)$. Let us define $\nu =t \mu +(1-t)\lambda$. By Proposition \ref{am_finding_I_sol}, there exists a convergent sequence $(V_n)$ of finite $\mathbb{F}$-sets with limiting IRS $\lambda$ such that $(X_n \sqcup V_n)$ is a convergent sequence of finite $\mathbb{F}$-sets with limiting IRS $\nu$, and  
\begin{equation*}
\frac{\lvert X_n \rvert}{\lvert X_n \sqcup V_n \rvert} \to t \quad \text{as } n \to \infty\text{.}
\end{equation*} 
Since $\nu \in \IRS_{\cogen}(\Gamma)$, there exists a convergent sequence $(Y_n)$ of finite $\Gamma$-sets with limiting IRS $\nu$ by Lemma \ref{fin_X}. By replacing each $Y_n$ with the disjoint union of $n$ copies of $Y_n$, which has the same associated IRS, we may assume $\lvert Y_n \rvert  \to \infty$. We can therefore assume $\lvert Y_n \rvert = \lvert X_n \sqcup V_n \rvert$ for all $n \in \mathbb{N}$ by Lemma \ref{sequ_size}. Since $\Gamma$ is amenable, $d_{\gen}(X_n \sqcup V_n, Y_n) \to 0$ by Proposition \ref{gen_am_rev}. Observe that 
\begin{equation*}
D(X_n,Y_n) \le \frac{\lvert X_n \sqcup V_n \rvert}{\lvert X_n \rvert}d_{\gen}(X_n \sqcup V_n, Y_n)\text{.}
\end{equation*}
Since $\intervalset \subseteq (0,1]$, we have $t \neq 0$, so the sequence $\left( \frac{\lvert X_n \sqcup V_n \rvert}{\lvert X_n \rvert} \right)$ is bounded above and $D(X_n,Y_n) \to 0$. We have shown that $(Y_n)$ is an $\intervalset$-flexible-solution to $(X_n)$. By Lemma \ref{only_convergent}, $\Gamma$ is  $\Perm_{\pintervalset}$-stable.  

Now suppose $\Gamma$ is $\coso_{\intervalset}^{\local}$-stable. Then there exist $\lambda \in \IRS_{\coF}(\Gamma)$ and $t \in \intervalset$ such that $t \mu +(1-t)\lambda \in \IRS_{\cogen}^{\local}(\Gamma) \subseteq \IRS_{\coF}(\Gamma)$. Let us define $\nu=t\mu+(1-t)\lambda$. Again, by Proposition \ref{am_finding_I_sol}, there exists a convergent sequence $(V_n)$ of finite $\mathbb{F}$-sets with limiting IRS $\lambda$ such that $(X_n \sqcup V_n)$ is a convergent sequence of finite $\mathbb{F}$-sets with limiting IRS $\nu$, and  
\begin{equation*}
\frac{\lvert X_n \rvert}{\lvert X_n \sqcup V_n \rvert} \to t \quad \text{as } n \to \infty\text{.}
\end{equation*}  
Since $\nu \in \IRS_{\cogen}^{\local}(\Gamma)$, Lemma \ref{fin_X}\textup{(ii)} gives a truncated approximation $(\Gamma_n)$ of $\Gamma$ and a sequence $(Y_n)$ of finite $\mathbb{F}$-sets with associated IRSs $(\nu_n)$ that converge to $\nu$ and $\nu_n \in \IRS_{\findex}(\Gamma_n)$ for each $n \in \mathbb{N}$. Therefore $(Y_n)$ is a local $\Gamma$-set. By replacing each $Y_n$ with the disjoint union of $n$ copies of $Y_n$, which has the same associated IRS, we may assume $\lvert Y_n \rvert \to \infty$. We can therefore assume $\lvert Y_n \rvert = \lvert X_n \sqcup V_n \rvert$ for all $n \in \mathbb{N}$ by Lemma \ref{sequ_size}, using Lemma \ref{sequ_size}\textup{(i)} to ensure $(Y_n)$ is still a local $\Gamma$-set. We can now repeat the remainder of the proof from the non-local case.
\end{proof}

\begin{coroll} \label{flex_am_equiv}
Suppose $\Gamma$ is amenable. Then $\Gamma$ is $\Perm_{\pflexible}$-stable (resp. $\Perm_{\pflexible}^{\local}$-stable) if and only if $\Gamma$ is $\Perm$-stable (resp. $\Perm^{\local}$-stable). 
\end{coroll}
\begin{proof}
By Lemma \ref{usual-flex-def} and Theorem \ref{I_am_case}, $\Gamma$ is $\Perm_{\pflexible}$-stable (resp. $\Perm_{\pflexible}^{\local}$-stable) if and only if $\Gamma$ is $\coso$-stable (resp. $\coso^{\local}$-stable). By Theorem \ref{BLT_I_ver} (resp. Theorem \ref{BLT_I_ver_local}), $\Gamma$ is $\coso$-stable (resp. $\coso^{\local}$-stable) if and only if $\Gamma$ is $\Perm$-stable (resp. $\Perm^{\local}$-stable).  
\end{proof}

The non-local case of Corollary \ref{flex_am_equiv} reproves Ioana’s result \cite[Lemma 3.2]{IOANA2020108729}.

\begin{thm} \label{all_ver_stab_main}
Let $\Gamma$ be a finitely generated group, and $\intervalset$ an interval as in equation (\ref{intervalset_def}).
\begin{itemize}
\item[\textup{(i)}] If $\Gamma$ is $\Perm_{\pintervalset}$-stable (resp. $\Perm_{\pintervalset}^{\local}$-stable), then $\IRS_{\coF}(\Gamma) = \IRS_{\intervalset}(\Gamma)$ (resp. $\IRS_{\coF}(\Gamma) = \IRS_{\intervalset}^{\local}(\Gamma)$). 
\item[\textup{(ii)}] Suppose $\Gamma$ is amenable. Then $\Gamma$ is $\Perm_{\pintervalset}$-stable (resp. $\Perm_{\pintervalset}^{\local}$-stable) if and only if $\IRS(\Gamma) = \IRS_{\intervalset}(\Gamma)$ (resp. $\IRS(\Gamma) = \IRS_{\intervalset}^{\local}(\Gamma)$).
\end{itemize}
\end{thm}
\begin{proof}
By definition, $\Gamma$ is $\coso_{\intervalset}$-stable (resp. $\coso_{\intervalset}^{\local}$-stable) if and only if $\IRS_{\coF}(\Gamma) = \IRS_{\intervalset}(\Gamma)$ (resp. $\IRS_{\coF}(\Gamma) = \IRS_{\intervalset}^{\local}(\Gamma)$). Therefore, Theorem \ref{forward_I} proves part \textup{(i)}.

Suppose $\Gamma$ is amenable. By Proposition \ref{Am_all_co}, $\IRS(\Gamma) = \IRS_{\coF}(\Gamma)$. Hence $\Gamma$ is $\coso_{\intervalset}$-stable (resp. $\coso_{\intervalset}^{\local}$-stable) if and only if $\IRS(\Gamma) = \IRS_{\intervalset}(\Gamma)$ (resp. $\IRS(\Gamma) = \IRS_{\intervalset}^{\local}(\Gamma)$). Therefore, Theorem \ref{I_am_case} proves part \textup{(ii)}.  
\end{proof}

Theorem \ref{alpha-stab} follows immediately from Theorem \ref{all_ver_stab_main}.

\Needspace{7\baselineskip}
\begin{coroll} \label{all_face_ver}
Let $\Gamma$ be a finitely generated group.
\begin{itemize}
\item[\textup{(i)}] If $\Gamma$ is $\Perm_{\plin}$-stable (resp. $\Perm_{\plin}^{\local}$-stable), then $\IRS_{\cogen}(\Gamma)$ (resp. $\IRS_{\cogen}^{\local}(\Gamma)$) is not contained in any proper face of $\IRS_{\coF}(\Gamma)$. 
\item[\textup{(ii)}] Suppose $\Gamma$ is amenable. Then $\Gamma$ is $\Perm_{\plin}$-stable (resp. $\Perm_{\plin}^{\local}$-stable) if and only if $\IRS_{\cogen}(\Gamma)$ (resp. $\IRS_{\cogen}^{\local}(\Gamma)$) is not contained in any proper face of $\IRS(\Gamma)$. 
\end{itemize}
\end{coroll} 
\begin{proof}
By Corollary \ref{I_face}, $\Gamma$ is $\coso_{\lin}$-stable (resp. $\coso_{\lin}^{\local}$-stable) if and only if $\IRS_{\cogen}(\Gamma)$ (resp. $\IRS_{\cogen}^{\local}(\Gamma)$) is not contained in any proper face of $\IRS_{\coF}(\Gamma)$. By Theorem \ref{forward_I}, we have proved part \textup{(i)}. Now suppose $\Gamma$ is amenable. By Proposition \ref{Am_all_co}, $\IRS(\Gamma) = \IRS_{\coF}(\Gamma)$. By Theorem \ref{I_am_case}, we have proved part \textup{(ii)}. 
\end{proof}

Theorem \ref{face-main} follows immediately from Corollary \ref{all_face_ver}.

\bibliographystyle{amsplain}
\bibliography{references}

\end{document}